\documentclass[11pt,reqno]{amsart}
\usepackage{amsgen, amstext,amsbsy,amsopn, amsthm, amsfonts,amssymb,amscd,amsmath,euscript,enumerate,url,verbatim,calc,xypic,tikz}
\usepackage{hyperref}
\usepackage{MnSymbol}
\usepackage{pgfkeys}
\usepackage{mathtools}
\usepackage{eqnarray,amsmath}

\let\emptyset\varnothing

\def\multiset#1#2{\ensuremath{\left(\kern-.3em\left(\genfrac{}{}{0pt}{}{#1}{#2}\right)\kern-.3em\right)}}

\usetikzlibrary{arrows}
\newcommand{\midarrow}{\tikz \draw[-triangle 90] (0,0) -- +(.1,0);}
\usepackage{latexsym}
\usepackage{graphics}
\usepackage{color}
\usepackage{lastpage}
\usepackage{fancyhdr}
\usepackage{multirow}
\allowdisplaybreaks
\usepackage{graphicx}
\graphicspath{ {F:/IMAGES/} }

\newcommand{\supp}{\operatorname{supp}}
\newcommand{\lcm}{\operatorname{lcm}}

\newcommand{\Ass}{\operatorname{Ass}}

\newcommand{\rad}{\operatorname{rad}}

\newcommand{\sdefect}{\operatorname{sdefect}}

\newcommand{\proset}{\,\mathrel{\lower 4pt\hbox{$\scriptscriptstyle/$}
		\mkern -14mu\subseteq }\,} 

\newtheorem{theorem}{Theorem}[section]
\newtheorem{corollary}[theorem]{Corollary}
\newtheorem{lemma}[theorem]{Lemma}
\newtheorem{proposition}[theorem]{Proposition}

	\usepackage{amsmath}
	\newtheorem{notation}[theorem]{Notation}

	\theoremstyle{definition}
	
	\newtheorem{remark}[theorem]{Remark}
	\newtheorem{definition}[theorem]{Definition}

	\newtheorem{example}[theorem]{Example}
	\title[Symbolic Powers of edge ideals of $k$-edge weighted VEW graphs] {Symbolic Powers of edge ideals of $k$-edge weighted VEW graphs}
	\author[D.K. Pradhan ]{Dipak Kumar Pradhan$^*$  }

	\thanks{AMS Classification 2010: 05C22, 13D02, 13D45, 05C25, 05C38, 05E40}
	\thanks{$^*$ Corresponding author}

\address{Department of Mathematics, S.N. Degree College, Kendrapara, Utkal University,  Odisha, INDIA - 754220.}\email{dipakmaths123@gmail.com}

\begin{document}
		\maketitle
		
		\begin{abstract}
			Let $D$ be a $k$-edge weighted VEW graph and $I=I(D)$ be its edge ideal.  If $D$  contains an induced odd cycle    of length $2n+1$, under certain condition,  we show that   $ {I(D)}^{(n+1)} \neq {I(D)}^{n+1}$. We give necessary and sufficient condition for the equality of ordinary and symbolic powers of edge ideals of  $k$-edge weighted VEW graphs having each  edge  in some induced  odd cycle of it. We characterize the   $k$-edge weighted naturally oriented VEW unicyclic graphs with  unique odd cycles and   $k$-edge weighted naturally oriented VEW even cycles for the equality of ordinary and symbolic powers of their edge ideals. Let $ D^{\prime} $ be the  $k$-edge weighted VEW graph obtained from  $D$   after replacing both the weights of vertices of $V^*$ which are sinks and weights of vertices of $V^o$ by weight $k$. We show that the symbolic powers of $I(D)$ and $I(D^{\prime})$ behave in a similar way.
		As an application,	we characterize the     $k$-edge weighted   VEW even cycles of length $4$, which are not naturally oriented, for the equality of ordinary and symbolic powers of their edge ideals.
		Finally,  if $D$ is any $k$-edge weighted VEW star graph, we prove that $ {I(D)}^{(s)} =   {I(D)}^s $ for all $s \geq 2.$\\
			
		\end{abstract}

		\section{Introduction}
		
A \textit{directed graph} or\textit{ digraph} $D=(V(D),E(D))$ consists of a finite set $V(D)$ of vertices together with a prescribed collection $E(D)$ of ordered pairs of distinct vertices called edges or arrows. If $ (u,v) \in E(D),$ then we call it a directed edge, where the direction is from $ u $ to $ v $ and $ u $ (respectively $ v $) is called the initial vertex (respectively the terminal vertex). An oriented graph is a directed graph without multiple edges or loops. In other words, an oriented graph $D$ is a simple graph $G$ together with an orientation of its edges. 
An oriented graph $D$ is called vertex-edge weighted oriented if it is equipped with two weight functions $w:V(D)\longrightarrow \mathbb N$ and $w':E(D) \longrightarrow \mathbb N $. In fact, a vertex-edge weighted oriented graph (notationally VEW graph) $D$ is a quadruplet $D=(V(D), E(D), w,w')$, where  $V(D)$ and  $E(D)$ are the vertex set and edge set,  respectively, the weight of a vertex $x_i\in V(D)$ is $w(x_i)$, denoted by $w_i$ and the weight of an edge $(x_i,x_j) \in E(D)$ is $w((x_i,x_j))$ denoted by $w_{(x_i,x_j)}$.     If       we fix weight of each edge as $k$, i.e., $w_{(x_i,x_j)} = k$ for each edge $ (x_i,x_j) \in E(D)    $, 
then $D$ is called as {\rm $k$-edge weighted} VEW graph.  If $V(D)=\{x_1,\ldots ,x_n\},$ then we can regard each vertex $x_i$ as a variable and consider the polynomial ring $R=\mathbb{K}[x_1,\ldots ,x_n]$ over a field $\mathbb{K}$. Then the edge ideal of a $k$-edge weighted VEW graph $D$ is defined as
$$ I(D)  =  (x_i^{\min\{k,w(x_i)\}} x_j^{\max\{k,w(x_j)\}}~|~(x_i,x_j) \in E(D) ).$$

The underlying graph of $ D $ is the simple graph $ G $ whose
vertex set is $V(G) = V(D) $ and whose edge set is $E(G)= \left\{
\{u,v\}~|~(u, v) \in E(D)  \right\}.$  The edge ideal of $ G $ is 
$I(G) = ( uv ~|~  \{u, v\} \in E(G) ).$
If $w_{(x_i,x_j)} = 1 $ for all $(x_i, x_j) \in E(D)  $ and $w(x_i)=1$ for all $x_i \in V(D)$, then $I(D) = I(G)$.    
By taking all edge weights to $1$, VEW edge ideal becomes the vertex weighted oriented ideal, which was initially studied in \cite{pitones}.

In this paper, we study {\rm $k$-edge weighted} VEW graphs, that is, VEW
graphs with all edges of weight $k$. Then the edge ideal of a $k$-edge weighted VEW graph $D$ is defined as
$$ I(D)  =  (x_i^{\min\{k,w(x_i)\}} x_j^{\max\{k,w(x_j)\}}~|~(x_i,x_j) \in E(D) ).$$

If a vertex $x_i$ of $D$ is a source (i.e., it has only arrows leaving $x_i$), then we always assume $w(x_i)\leq k$. Indeed, if $w(x_i)>k$, then for every edge $(x_i,x_j)\in E(D)$ we have 
$x_i^{\min\{k,w(x_i)\}}x_j^{\max\{k,w(x_j)\}}=x_i^{k}x_j^{\max\{k,w(x_j)\}}$, because $\min\{k,w(x_i)\}=k$. Hence the generators of $I(D)$ involving $x_i$ do not depend on the exact value of $w(x_i)$ when $w(x_i)>k$. Therefore, we always assume $w(x_i)\le k$. Similarly, if a vertex $x_i$ of $D$ is a sink (i.e., it has only arrows coming towards $x_i$), we always assume $w(x_i)\ge k$. Indeed, if $w(x_i)<k$, then for every edge $(x_j,x_i)\in E(D)$ we have
$x_j^{\min\{k,w(x_j)\}}x_i^{\max\{k,w(x_i)\}}=x_j^{\min\{k,w(x_j)\}}x_i^{k}$, since $\max\{k,w(x_i)\}=k$. Hence the generators of $I(D)$ involving $x_i$ do not depend on the exact value of $w(x_i)$ when $w(x_i)<k$. Therefore, we always assume $w(x_i)\ge k$.  If $k=1$, then $ I(D)  =  (x_i x_j^{w(x_j)}~|~(x_i,x_j) \in E(D))$ is called edge ideal of $1-$edge weighted VEW graph. For edge ideal of any $1$-edge weighted VEW graph (i.e., weighted oriented graph), unmixedness, Cohen-Macaulayness, componentwise linearity, Castelnuovo-Mumford regularity and symbolic powers have been studied broadly in \cite{kanoy1,  cpr22,  gmsv18, H.T-2018,   kumar1,kumar2, kumar3, mandal1,mandal2,mandal3,mandal4, pitones, zhu}.	
\vspace{0.2cm}\\
In general, even for monomial ideals comparison of ordinary and symbolic powers  is a difficult problem. For simple graphs, by \cite[Theorem 5.9]{simis}, we know that all the ordinary and symbolic powers
of edge ideal  coincide if and only if the graph is bipartite. But there is no such result for $k-$edge weighted VEW graphs. As the edge ideal of a $k-$edge weighted VEW graph depends upon the orientation of edges, value of $k$ and weights on vertices, it is actually difficult to get the necessary and sufficient condition, even for a particular class of $k-$edge weighted VEW graphs.  If a simple graph $G$ contains an induced odd cycle of length $2n+1$, we know that    $ {I(G)}^{(n+1)} \neq {I(G)}^{n+1} $.  We prove that the same is true for  $k-$edge weighted VEW graphs, if $D$  contains an induced odd cycle $   D^{\prime}     $    of length $2n+1$, under certain condition, we show that  $ {I(D)}^{(n+1)} \neq {I(D)}^{n+1}$ (see Proposition \ref{oddcycle}).  As one of its application, we characterize  the  $k-$edge weighted VEW graphs having each  edge  in some induced  odd cycle of it, for the equality of ordinary and symbolic powers of its edge ideal in Theorem \ref{oddcycle2}.    Also we characterize the  $k-$edge weighted VEW naturally oriented unicyclic graphs with  unique odd cycles and $k-$edge weighted VEW naturally oriented even cycles for the equality of ordinary and symbolic powers of their edge ideals (see Theorem \ref{unicyclic}, Corollary \ref{evencycle1} and Proposition \ref{evencycle2}, respectively).
\vspace*{0.1cm}\\
Let $ D^{\prime} $ be the  $k-$edge weighted VEW graph obtained from  $D$   after replacing the weights of vertices with  weight $ \neq $ k which are sinks, by   weight $k$. If we assume all vertices of $D$ with  weight $ \neq $ k are sinks, then $ D^{\prime} = G $ and in \cite{pradhan}, we proved that the symbolic powers of $I(D)$ and $I(G)$ behave in a similar way. In this paper, even if we do not assume all vertices of $D$  with with  weight $ \neq $ k are sinks, we show that the symbolic powers of $I(D)$ and $I(D^{\prime})$  behave in a similar way (see Theorem \ref{sym.theorem.1}). We prove that the symbolic defects of edge ideals of $D$ and $D^{\prime}$ are the same in Proposition \ref{sdefect} and so we have ${{I(D^{\prime})}}^{(s)} = {I(D^{\prime})}^s $  if and only if $ {I(D)}^{(s)} = {I(D)}^s $ for each $s \geq 1.$ As an instant application of this result, we characterize
the $k-$edge weighted VEW even cycles of length $ 4 $ which are not naturally oriented for the equality of all the ordinary and symbolic powers of their edge ideals (see Proposition \ref{evencycle4}).
Finally  in Theorem \ref{stargraph},  we prove the equality of  ordinary and
symbolic powers of edge ideal of any $k-$edge weighted VEW star graph.

\section{Preliminaries}    
Below we recall some definitions and results for the $k-$edge weighted VEW graph $ D .$ 
In this section, we study the strong vertex covers of a $k-$edge weighted VEW graph $D.$  

\begin{definition}
	Let $D$ be a $k-$edge weighted VEW graph.	A vertex cover $ C $ of $ D $ is a subset of $  V(D)  $ such that if $ (x, y) \in E(D) ,$ then
	$ x \in C $ or  $ y \in C . $ A vertex cover $ C $ of $ D $ is minimal if each proper subset of $ C $ is not a
	vertex cover of $ D. $ We set $(C)$ to be the ideal generated by the variables in $C.$
\end{definition}
\begin{remark}\cite[Remark 3.2]{dipak}\label{s.v.00}
	Let $D$ be a $k-$edge weighted VEW graph with the underlying simple graph $G$. Then $ C $ is a minimal vertex cover of $ D $ if and only if $ C $ is a minimal vertex cover of $ G. $
\end{remark}
\begin{definition}
	Let $D$ be a $k-$edge weighted VEW graph.	Let $ x $ be a vertex of  $ D, $ then the sets $ N_D^+ (x) =	\{y : (x, y) \in E(D)\}  $ and  $ N_D^- (x) = \{y : (y, x) \in E(D)\}  $ are called the out-neighbourhood and the in-neighbourhood of $ x $, respectively. Moreover, the neighbourhood of $ x $ is the set $ N_D(x) = N_D^+ (x)\cup N_D^- (x)$ and $N_D[x]=N_D(x) \cup \{x\}$.  Define $\deg_D(x) = |N_D(x)|$ for  $ x \in V(D) $. For $S \subseteq V(D)$, set $\displaystyle{N_D^+(S) = \bigcup_{x \in S}N_D^+(x)}$.  A vertex $ x \in V(D) $ is called a source vertex if $N_D (x)= N_D^+ (x) .$ 
	A vertex $ x \in V(D) $ is called a sink vertex if $N_D (x)= N_D^- (x) .$  
\end{definition}

\begin{definition}\cite[Definition 3.4]{dipak}\label{L1L2L3}
	Let $ C $ be a vertex cover of a $k-$edge weighted VEW graph $ D $ and  $ C^c $ is the complement of $  C ,$ i.e., $ C^c = V(D) \setminus C. $ Then    	we define \vspace*{0cm}\\
	\hspace*{3cm}$ L_1^D(C) = \{x \in C ~|~ N_D^+ (x) \cap C^c \neq        \emptyset \}, $ \vspace*{0.2cm}\\
	\hspace*{2.85cm} $L_2^D(C) = \{x \in C ~|~x\notin L_1^D(C) ~\mbox{and}~  N_D^- (x) \cap C^c \neq   \emptyset \}$ and  \vspace*{0.2cm}\\ 
	\hspace*{2.8cm}  $ L_3^D(C) = C \setminus (L_1^D(C) \cup L_2^D(C))$.
\end{definition}

\begin{lemma}\cite[Proposition 3.5]{dipak}\label{L3}  
	Let $ C $ be a vertex cover of a $k$-edge weighted VEW graph $ D  $.  Then $ L_3^D(C) =\{x\in  C~|~N_D(x) \subset C\}$. Moreover, $ L_3^D(C) =\emptyset $ if  and  only  if $ C $ is  a minimal vertex cover of $ D.$
\end{lemma}

\begin{remark}\cite[Remark 3.6]{dipak}\label{rem-sink-source}
	In a $k-$edge weighted VEW graph $D$, if $x$ is a source vertex, then $w(x) \leq k$, whereas if $x$ is a sink vertex, then $w(x) \geq k$.
\end{remark}

\begin{notation}
	Set $ V^{*}(D) = \{v \in V(D) \mid N_D^{-}(v) \neq \emptyset  ~\mbox{and}~ w(v) \neq k\}$, i.e., the set of non-source vertices of $D$ with weight $ \neq k$.  
\end{notation}

\begin{notation}
	Set $ V^{o}(D) = \{v \in V(D) \mid N_D^{-}(v) = \emptyset  ~\mbox{and}~ w(v) <   k\}$, i.e., the set of source vertices of $D$ with weight $ < k$.   
\end{notation}

\begin{definition}\cite[Definition 3.8]{dipak}
	A vertex cover $ C $ of $ D $ is strong if for each $ x \in L_3^D(C)  $, there is $(y, x) \in E(D)$
	such that $ y   \in L_2^D(C) \cup L_3^D(C)$ with $ y \in   V^{*}(D)$.
\end{definition}

\begin{remark}\cite[Remark 3.9]{dipak}\label{s.v.1}
	A vertex cover $ C $ of $ D $ is strong if for each $ x \in L_3^D(C)  $ there exist $ y \in N_D^-(x) \cap  V^{*}(D) \cap [L_2^D(C) \cup L_3^D(C)]$.       
	A vertex cover $ C $ of $ D $ is not strong if for some $ x \in L_3^D(C)  $, either $ y   \in L_1^D(C) $, or   $ w(y) = k $, or $y$ is a source vertex  for all $ y \in N_D^-(x) $.       
\end{remark}

\begin{remark}\cite[Remark 3.9]{dipak}\label{VD}
	If $C=V(D)$, then  $ L_1^D(C) = \emptyset,$ $ L_2^D(C) = \emptyset, $ and $ L_3^D(C) =  V(D)$.	Therefore,  $ V(D) $  is  strong if and only if for each $ x \in V(D)  $ there exist $ y \in N_D^-(x) \cap  V^{*}(D)$.  
\end{remark}

\begin{example}
	Consider the  $5-$edge weighted VEW bipartite graph $D_1$ and the $9-$edge weighted VEW odd cycle $D_2$  as in Figure \ref{fig.0}.
	\begin{figure}[!ht]  
		\begin{tikzpicture}[scale=1.6]
			\begin{scope}[thick, every node/.style={sloped,allow upside down}] 
				\definecolor{ultramarine}{rgb}{0.07, 0.04, 0.56} 
				\definecolor{zaffre}{rgb}{0.0, 0.08, 0.66}

				\node at (2.8,-0.3) {$x_5$};
				\node at (4.8,-0.3) {$x_4$};
				\node at (2.5,1.6) {$x_{1}$};
				\node at (5.1,1.6) {$x_3$};
				\node at (3.8,2.7) {$x_2$};

				\node at (2.7,0.1) {$2$};  
				\node at (4.9,0.1) {$6$};
				\node at (2.3,1.3) {$1$};
				\node at (5.3,1.3) {$8$};
				\node at (3.5,2.5) {$6$}; 
				
				\node at (2.9,2.1) {$6$};  
				\node at (4.6,2.15) {$6$};
				\node at (5.15,0.6) {$6$};
				\node at (3.8,-0.4) {$6$};
				\node at (2.45,0.6) {$6$};

				\draw[fill] (3,0) --node {\midarrow}(4.6,0);
				\draw[fill] (4.6,0) --node {\midarrow}(5.1,1.3);
				\draw[fill] (3,0) --node {\midarrow}(2.5,1.3);
				\draw[fill] (3.8,2.4) --node {\midarrow}(5.1,1.3);
				\draw[fill] (2.5,1.3) --node {\midarrow}(3.8,2.4);

				\draw [fill] [fill] (3,0) circle [radius=0.04];
				\draw [fill] [fill] (4.6,0) circle [radius=0.04];
				\draw [fill] [fill] (5.1,1.3) circle [radius=0.04];
				\draw [fill] [fill] (3.8,2.4) circle [radius=0.04];
				\draw [fill] [fill] (2.5,1.3) circle [radius=0.04];

				\node at (3.8,-0.9) {$D_2$};

				\node at (0.3,0) {$x_6$};
				\node at (0.3,1.3) {$x_4$};
				\node at (0.3,2.6) {$x_{2}$};
				\node at (-2.3,0) {$x_5$};
				\node at (-2.3,1.3) {$x_3$};
				\node at (-2.3,2.6) {$x_{1}$};
				
				\node at (0,0.3) {$8$};
				\node at (0,1.6) {$6$};
				\node at (0,2.9) {$3$};
				\node at (-2,0.3) {$7$};
				\node at (-2,1.6) {$1$};
				\node at (-2,2.9) {$2$};

				\node at (-0.8,-0.3) {$5$};
				\node at (-1.2,0.8) {$5$};
				\node at (-0.8,1.5) {$5$};
				\node at (-1.2,2.1) {$5$};
				\node at (-0.8,2.9) {$5$};
				\node at (-0.8,1.5) {$5$};

				\draw [fill] [fill] (-2,0) circle [radius=0.04];
				\draw [fill] [fill] (-0,0) circle [radius=0.04];
				\draw [fill] [fill] (-2,1.3) circle [radius=0.04];
				\draw [fill] [fill] (-0,1.3) circle [radius=0.04];
				\draw [fill] [fill] (-2,2.6) circle [radius=0.04];
				\draw [fill] [fill] (-0,2.6) circle [radius=0.04];

				\draw[fill] (-2,2.6) --node {\midarrow}(-0,2.6);
				\draw[fill] (-0,2.6) --node {\midarrow}(-2,1.3);
				\draw[fill] (-2,1.3) --node {\midarrow}(-0,1.3);
				\draw[fill] (-0,1.3) --node {\midarrow}(-2,0);
				\draw[fill] (-2,0) --node {\midarrow}(-0,0);

				\node at (-1,-0.9) {$D_1$};
			\end{scope}
		\end{tikzpicture}
		\caption{Two  $k$-edge weighted VEW graphs}\label{fig.0} 
	\end{figure}
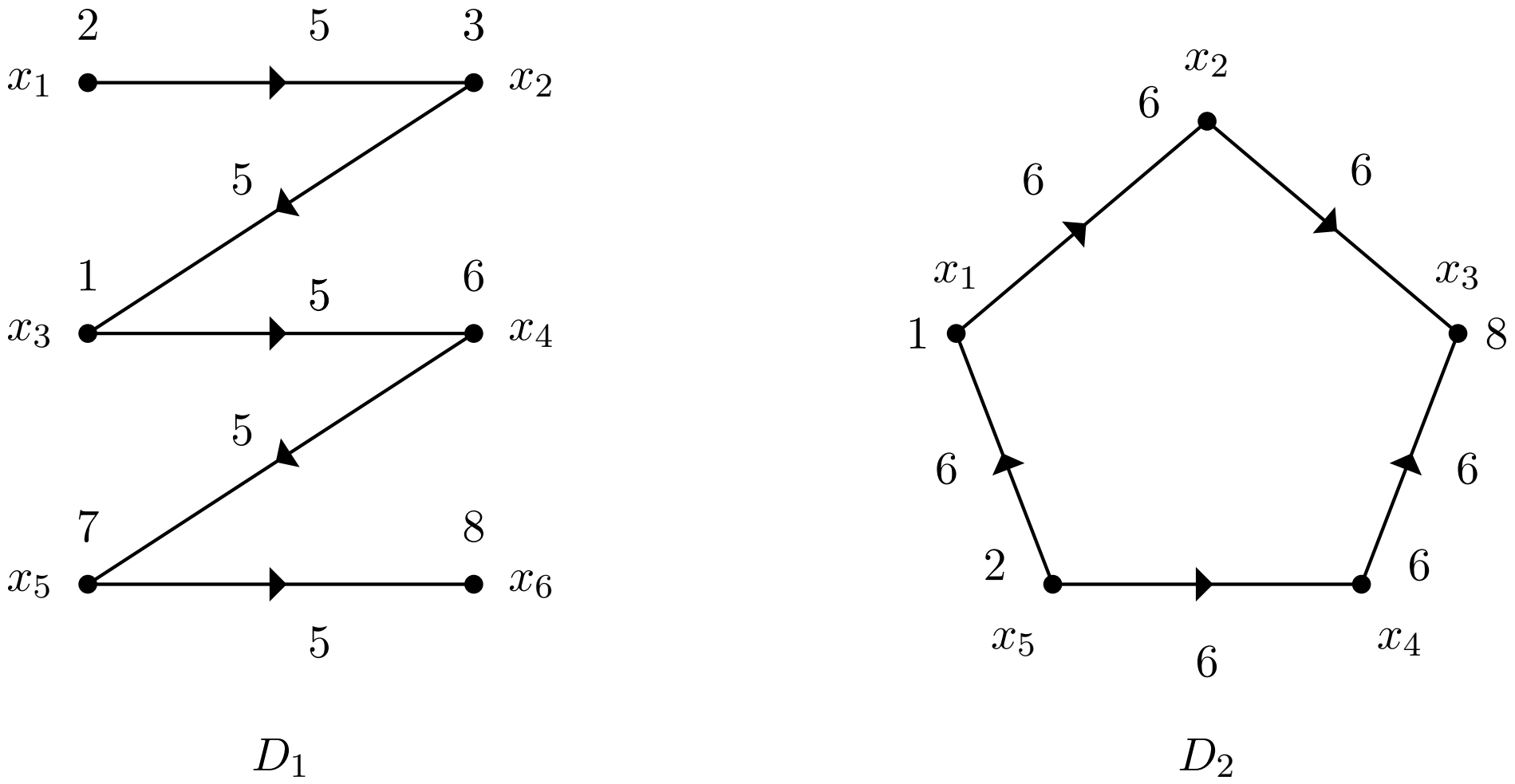

		Note that $ V^*(D_1)= \{x_2,x_3,x_4,x_5,x_6 \}$ and $V^*(D_2)= \{x_1,x_3\}$. 
	Consider one vertex cover $C_1=\{x_1,x_3,x_5,x_6\}$ of $D_1$. Here $L_1(C_1) = \{x_1,x_3\}$, $L_2(C_1) = \{x_5\}$ and $L_3(C_1) = \{x_6\}$. Since $x_5 \in N_{D_1}^-(x_6) \cap V^*({D_1})\cap L_2(C_1)$, $C_1$ is strong.
	Now, we consider one vertex cover $C_2=\{x_1,x_2,x_3,x_4,x_5\}$ of $D_2$. Here $L_1(C_1) = \emptyset$, $L_2(C_1) = \phi$ and $L_3(C_1) = \{x_1,x_2,x_3,x_4,x_5\}$. For $x_3 \in L_3(C_1)$, we have $ N_{D_2}^-(x_3) =\{x_2, x_4\}$ and $ \{x_2, x_4\} \cap V^*(D_2) = \phi $. Thus, $C_2$ is not strong.
	
\end{example}

\begin{lemma}\cite[Corollary 3.12]{dipak}\label{MV}
	If $ C $ is a minimal vertex cover of  $ D $, then $ C $ is strong.    
\end{lemma}

\begin{definition}\cite[Definition 4.3]{dipak}
	Let $ C $ be a vertex cover of a $k-$edge weighted VEW graph $ D $. The irreducible ideal associated to $ C $ is the
	ideal
	
	$$I_C  =  ( \{x_i^{\min\{k, w(x_i)\}}~|~x_i \in L_1(C)   \}    \cup    \{x_j^{\max\{k, w(x_j)\}}~|~x_j \in  L_2(C) \cup L_3(C) \} )      .$$

\end{definition}

\begin{lemma}\cite[Lemma 4.4]{dipak}\label{edge}
	Let $ D $ be a $k-$edge weighted VEW graph. Then $ I(D) \subseteq  I_C $, for each vertex cover $ C $ of $ D $.

\end{lemma}

The next lemma describes the irreducible decomposition of the edge ideal of a  weighted oriented graph $ D $.

\begin{lemma}\cite[Theorem 4.10, Remark 4.11]{dipak}\label{s.v.2}
	Let $ D $ be  a weighted oriented graph and $C_1,\ldots, C_s$ are the strong vertex covers of $ D ,$ then  the irredundant irreducible decomposition of $ I(D) $ is
	$$I(D) =  I_{C_1} \cap\cdots\cap I_{C_s} $$ 
	where each $ I_{C_i} = ( \{x_i^{\min\{k,w(x_i)\}}~|~x_i \in L_1^D(C_i)\} \cup \{x_j^{\max\{k,w(x_j)\}}~|~x_j \in L_2^D(C_i) \cup L_3^D(C_i)\} ) ,$   $ \rad(I_{C_i})=P_i = (C_i)$.
\end{lemma}
\begin{corollary}\cite[Remark 4.11]{dipak}\label{s.v.3}
	Let $ D $ be a weighted oriented graph. Then $ P $ is an associated 
	prime of $ I(D) $ if and only if $ P = (C) $ for some strong vertex cover $ C $ of $ D. $
\end{corollary}

Let $ I \subset R$ and $ I = Q_1\cap \cdots \cap Q_m $ be a primary decomposition of ideal $I$. For $ P \in \Ass(R/I), $
we denote $ Q_{\subseteq P} $ to be the intersection of all $ Q_i $ with 
$ \sqrt{Q_i} \subseteq P.  $ If $C$ is a  strong vertex cover of a weighted oriented graph $ D $, then $(C)  \in \Ass(R/I(D))$. 
We denote   $ I_{\subseteq {C}} $ as  $ I_{\subseteq {(C)}} $. In the following lemma, we write the \cite[Theorem 3.7]{cooper} for edge ideals of $k$-edge weighted VEW graphs.
\begin{lemma}\cite[Theorem 3.7]{cooper}\label{cooper} Let $I$ be the edge ideal of a $k$-edge weighted VEW graph $ D $ and $C_1,\ldots,C_r$ are the maximal strong vertex covers of $D.$ Then  $$I^{(s)}=(I_{\subseteq {C_1}})^s \cap\cdots\cap (I_{\subseteq {C_r}})^s.$$ 
\end{lemma}

\begin{lemma}\cite[Lemma 4.3]{pradhan}\label{vc1}
	Let $D$ be a $k-$edge weighted VEW graph. 
	Then $V(D)$ is a strong vertex cover if
	and only if $ N_D^+(V^{*}(D)) = V(D) $. If so, then $ I(D)^{(m)} = I(D)^m $ for all $ m \geq 2 $.

\end{lemma}

\begin{lemma}\cite[Proposition 3.15]{dipak}\label{vc2}
	Let $ D $ be a $k$-edge weighted VEW graph. Assume that
	$ w(v) \neq k $  for all $ v \in V(D) $.	Then $ V (D) $ is a strong vertex cover if and only if $D$ does not contain any source vertex. 	
\end{lemma}


\begin{definition}
	A $k-$edge weighted VEW graph $D$ is called $k-$vertex weighted $k-$edge weighted VEW graph if weight of each vertex of $D$ equals to $k$.  
	
\end{definition}

\begin{lemma}\cite[Corollary 3.12]{pradhan}\label{kgraph2} 
	Let $D$ be  a  $k-$vertex weighted  $k-$edge weighted VEW graph  and its underlying graph is $G$.  Then   $ {{I(G)}}^{(m)} = {{I(G)}}^m $ if and only if $ {{I(D)}^{(m)}} = {{I(D)}^{m}} $ for each $ m \geq 1 $.    	
\end{lemma}

\begin{lemma}\cite[Corollary 3.13]{pradhan}\label{kgraph} 
	Let $D$ be  a  $k-$vertex weighted  $k-$edge weighted VEW graph  and its underlying graph is $G$. Then   $G$ is bipartite if and only if $ {{I(D)}^{(m)}} = {{I(D)}^{m}} $ for all $ m \geq 2 $.    	
\end{lemma}

\begin{definition}  
	Let $ I \subset R $ be a monomial ideal. Let $ \mathcal{G}(I) $ be the set of minimal
	generators of the ideal $ I $. Let $ J $ be the ideal we need to add to $ I^s $ to achieve $ I^{(s)}, $ i.e.,
	$ I^{(s)} = I^s + J $. We set $ \sdefect(I,s) $   equal to the number of elements of $ \mathcal{G}(J) $.	
\end{definition}

The following  lemma is based on the extension of ideals.

\begin{lemma}\cite[Excercise 1.18]{atiyah}\label{atiyah}
	Let $ f: A  \longrightarrow  B $ be a ring homomorphism. Let $I$ be an ideal of $A.$ The extension $I^e$ of  $I$  is the ideal $Bf(I)$  generated by $f(I)$ in $B$. If $I_1$ and $I_2$ are ideals of $ A $,   then	
	
	\begin{enumerate}
		\item[(a)] $(I_1 \cap I_2)^{e} \subseteq (I_1)^{e} \cap (I_2)^{e}$,
		\item[(b)] $(I_1 I_2)^{e} = (I_1)^{e}  (I_2)^{e}$.  
	\end{enumerate}

\end{lemma}

\begin{notation}
	Let  $g \in  k[x_1,\ldots,x_n]$ be a monomial. We define support of $g$ $=  \{x_i:x_i \divides g\}  $ and we denote it by $\supp(g).$

\end{notation}

\section{Equality of ordinary and symbolic powers of $ k-$edge weighted VEW Graphs}

In this section, we compare the ordinary and symbolic powers of edge ideals of $ k-$edge weighted VEW graphs containing  induced  odd cycles  and $ k-$edge weighted VEW naturally oriented even cycles.


In \cite[Proposition 4.10]{huneke}, if a simple graph contains an induced odd cycle $ C_{2n+1} = (x_1,\ldots,x_{2n+1}) $, the authors have shown that the $(n+1)-$th ordinary and symbolic power of its edge ideal are different. In this paper we  extend this  result for
$ k-$edge weighted VEW graphs under certain condition.

\begin{proposition}\label{oddcycle}
	Let $ D $ be a $ k-$edge weighted VEW graph.
	Let $ D^{\prime} $ be an induced  odd cycle with underlying graph  $ C_{2n+1} = (x_1,\ldots,x_{2n+1}) $ where $ V (C_{2n+1}) \nsubseteq
	N_D^+(V^{*}(D))$ and 
 $ V (C_{2n+1}) \setminus  
	N_D^+(V^{*}(D))$ contains one vertex $u$, that   satisfies one of the following three conditions:  
	
	\begin{enumerate}
		
		\item  $u$  is source  in   $D$,

		\item $u$ is not source in $D^{\prime}$,

		\item  $u$  is source  in  $D^{\prime}$ but not in $D$ with    $k/2 < w(u)< 2k$  in $D$.

	\end{enumerate} 
	Then $ I(D)^{(n+1)} \neq I(D)^{n+1}. $	    
\end{proposition}

\begin{proof}
	
	Let $w_i = w(x_i)$ for  $x_i \in V(C_{2n+1})$.   
Let  $a_i=\max\{k,w_i\}$ if $ N^-_{D^{\prime}}(x_i)  \neq  \phi$ (i.e., $x_i$ is not source in $D^{\prime}$)
  and $a_i=\min\{k,w_i\}$ if $ N^-_{D^{\prime}}(x_i)  =  \phi$ (i.e., $x_i$ is source in $D^{\prime}$).  We set $ m_{\{x_i,x_j\}} $ as the minimal generator of $ I(D^{\prime})$ corresponding to the edge
  $ \{x_i, x_j\} \in E(C_{2n+1}) $. Note that $ m_{\{x_i,x_j\}} $ can be $ x_i^{\min\{k,w_i\}}x_j^{\max\{k,w_j\}} $ or $ x_j^{\min\{k,w_j\}}x_i^{\max\{k,w_i\}} $ and $x_i^{a_i} x_j^{a_j}$ is multiple of  $ m_{\{x_i,x_j\}} $.
We claim that $    I(D)^{(n+1)} \setminus I(D)^{n+1}  \neq  \phi. $

	Let $ C $ be a maximal strong vertex cover of $ D $.	Let $ u \in  V (C_{2n+1}) \setminus N_D^+(V^*(D))$ be one vertex, that satisfies  one of the given three conditions.  	 
	Without loss of generality
	we can assume that $ u = x_1$.   Here $N_{D^{\prime}}(x_1)= \{x_2, x_{2n+1}\}.$

	Case 1:   Assume that $x_1$
	satisfies one of the following two conditions:

\begin{enumerate}
	\item[(a)]  $x_1$ is not source in $D^{\prime}$,
	
	\item[(b)]    $x_1$ is source in $D$.
\end{enumerate}	
	
	 We claim $f={x_1}^{a_1}\cdots{x_{2n+1}}^{a_{2n+1}}  \in I(D)^{(n+1)} \setminus I(D)^{n+1}$.

	Suppose  $x_1 \notin C$. Then for any   strong vertex cover $C^{\prime} \subseteq C,$ $x_1 \notin C^{\prime}$ and so $x_2$ and $x_{2n+1} \in C^{\prime}$. If $(x_2,x_1) \in E(D^{\prime}),$ then for each strong vertex cover $C^{\prime} \subseteq C,$ $ x_1 \in  N^+_{D}(x_2) \cap {C^{\prime}}^c$ and hence $x_2 \in L_1^D(C^{\prime})$. This implies $x_2^{{\min\{k,w_2\}}} \in I_{\subseteq C}.$ If $(x_1,x_2) \in E(D^{\prime}),$ then $x_2^{a_2} =   x_2^{{{\max\{k,w_2\}}}} \in I_{\subseteq C}.$ In both cases $x_2^{a_2} \in I_{\subseteq C}.$ By the same argument we can show $x_{2n+1}^{a_{2n+1}} \in I_{\subseteq C}.$
	By Lemma \ref{edge}, $m_{\{x_3,x_4\}},\ldots,m_{\{x_{2n-1},x_{2n}\}} \in I_{\subseteq C}$. So $x_{2}^{a_2}\cdot x_{2n+1}^{a_{2n+1}}\cdot m_{\{x_3,x_4\}}\cdots  m_{\{x_{2n-1},x_{2n}\}} \in ({I_{\subseteq C}})^{n+1}.$ Hence $f=x_1^{a_1}{x_2}^{a_2}\cdots{x_{2n+1}}^{a_{2n+1}}\in ({I_{\subseteq C}})^{n+1}$.
	
	 Suppose $x_1 \in C$. Since  $ x_1 \notin   N_D^+(V^*(D))$, by Remark \ref{strong}, we have $x_1 \notin L_3^D(C)$.    Note that $x_1 \in L_1^D(C) \cup L_2^D(C)$.   Thus by Lemma \ref{L3}, at least one element of $N_D(x_1)$ does not belong to $C$.  
	Then for any   strong vertex cover $C^{\prime} \subseteq C,$ at least one element of $N_D(x_1)$ does not belong to $C^{\prime}$ and so  $x_1 \in C^{\prime}$. For such $C^{\prime}$, $  x_1^{{\max\{k,w_1\}}} \in I_{C^{\prime}}$, and hence     $  x_1^{{\max\{k,w_1\}}} \in I_{\subseteq C}.$    If	$x_1$ is source in $D$, then  $x_1 \in L_1^D(C)$  since  $x_1 \notin L_3^D(C)$.  Then for each strong vertex cover $C^{\prime} \subseteq C,$  $x_1 \in L_1^D(C^{\prime})$ and so	   $x_1^{\min\{k,w_1\}}   \in I_{\subseteq C}.$ If $x_1$ is not source in $D^{\prime}$, $a_1 = {\max\{k,w_1\}}$. In both cases $x_1^{a_1} \in I_{\subseteq C}.$  By Lemma \ref{edge}, $m_{\{x_2,x_3\}},\ldots,m_{\{x_{2n},x_{2n+1}\}} \in I_{\subseteq C}$. So $x_1^{a_1}\cdot m_{\{x_2,x_3\}}\cdots   m_{\{x_{2n},x_{2n+1}\}} \in ({I_{\subseteq C}})^{n+1}.$ Hence $f={x_1}^{a_1}\cdots{x_{2n+1}}^{a_{2n+1}}\in ({I_{\subseteq C}})^{n+1}$. Similarly for any  maximal strong vertex cover $ C $  of $ D $, we can show $f={x_1}^{a_1}\cdots{x_{2n+1}}^{a_{2n+1}}\in ({I_{\subseteq C}})^{n+1}$. Hence $f \in I(D)^{(n+1)}$. It remains to show that $f \notin I(D)^{n+1}.$ Since $ \supp(f) = V(D^{\prime})$  and $D^{\prime}$ is an induced digraph of $D$, it is enough to show $f \notin I(D^{\prime})^{n+1}.$ Here $|\supp(f)| = 2n+1.$   Thus if we want to express $f$ as a multiple of product of some $n+1$ minimal generators of $I(D^{\prime}),$ then one $ x_i^{a_i} $ of $f$  must involve in two minimal generators of $I(D^{\prime})$. But by definition of $a_i,$ any $ x_i^{a_i} $ of $f$  can not involve in two minimal generators of $I(D^{\prime})$. 	Therefore $f={x_1}^{a_1}\cdots{x_{2n+1}}^{a_{2n+1}} \notin I(D^{\prime})^{n+1}.$ Thus $f \in I(D)^{(n+1)} \setminus I(D)^{n+1}$. Hence the proof follows.

Case 2:	   Assume that $x_1$  is source  in  $D^{\prime}$ but not in $D$ with    $k/2 < w(v )< 2k$  in $D$.

We claim $f=x_1^{{\max\{k,w_1\}}}{x_2}^{a_2}\cdots{x_{2n+1}}^{a_{2n+1}}  \in I(D)^{(n+1)} \setminus I(D)^{n+1}$.

 If  $x_1 \notin C$, then by the same argument we can show  $x_{2}^{a_2}\cdot x_{2n+1}^{a_{2n+1}}\cdot m_{\{x_3,x_4\}}\cdots  m_{\{x_{2n-1},x_{2n}\}} \in ({I_{\subseteq C}})^{n+1}.$ Hence $f=x_1^{{\max\{k,w_1\}}}{x_2}^{a_2}\cdots{x_{2n+1}}^{a_{2n+1}}\in ({I_{\subseteq C}})^{n+1}$.

 Suppose $x_1 \in C$.   Then by the same argument in Case 1,  for any   strong vertex cover $C^{\prime} \subseteq C,$   $x_1 \in C^{\prime}$, $  x_1^{{\max\{k,w_1\}}} \in I_{\subseteq C}$ and $f=x_1^{{\max\{k,w_1\}}}{x_2}^{a_2}\cdots{x_{2n+1}}^{a_{2n+1}}  \in   I(D)^{(n+1)}$. It remains to show that $f \notin I(D)^{n+1}.$ If we want to express $f$ as a multiple of product of some $n+1$ minimal generators of $I(D^{\prime}),$ then   $x_1^{{\max\{k,w_1\}}}$  or  some $ x_i^{a_i} $ of $f$  must involve in two minimal generators of $I(D^{\prime})$. But by definition of $a_i,$ any $ x_i^{a_i} $ of $f$  can not involve in two minimal generators of $I(D^{\prime})$.   Since  $k/2 < w(v )< 2k$,  $x_1^{{\max\{k,w_1\}}}$ can not involve in two minimal generators of $I(D^{\prime})$.  	Therefore $f=x_1^{{\max\{k,w_1\}}}{x_2}^{a_2}\cdots{x_{2n+1}}^{a_{2n+1}} \notin I(D^{\prime})^{n+1}.$ Thus $f \in I(D)^{(n+1)} \setminus I(D)^{n+1}$. Hence the proof follows.   
\end{proof}	

\begin{remark}
	The above proposition may not be true if we remove the given condition.

	\hspace*{0.5cm}  For example consider the  $4-$edge weighted VEW graph $D$ as in Figure \ref{fig.3}. Then $I(D) = (x_1^2x_2^4,x_2x_3^6,x_1^2x_3^6,x_4x_1^4)$. Here $D$ contains an induced  cycle  $D^{\prime}$ of length $3$ with $V(D^{\prime}) = \{x_1,x_2,x_3\}$.   
Also  $ V^*(D) =  \{x_1,x_2,x_3\}  $, $ N_D^+(V^*(D))  =  \{x_2,x_3\}   $ and  $  V (D^{\prime}) \setminus N_D^+(V^*(D)) = \{ x_1 \}$. Note that $x_1$ is  source in $D^{\prime}$ but not in $D$, with $w(x_1) = 2$ in $D$. 
	Using Macaulay $ 2 $, we see that $I(D)^{(2)} = I(D)^2$. 	
	\begin{figure}[!ht]
		\begin{tikzpicture}[scale=1.6]
			\begin{scope}[ thick, every node/.style={sloped,allow upside down}] 
				\definecolor{ultramarine}{rgb}{0.07, 0.04, 0.56} 
				\definecolor{zaffre}{rgb}{0.0, 0.08, 0.66}
				
				\draw [fill, black](7.5,-0.75) --node {\midarrow}(7.5,0.75);  
				\draw [fill, black](9,0) --node {\midarrow}(7.5,-0.75);
				\draw [fill, black](9,0) --node {\midarrow}(7.5,0.75);
				\draw[fill, black]  (10.5,0) --node {\midarrow}(9,0);

				\draw[fill] [fill] (7.5,-0.75) circle [radius=0.04];
				\draw[fill] [fill] (9,0) circle [radius=0.04];
				\draw[fill] [fill] (10.5,0) circle [radius=0.04];
				\draw[fill] [fill] (7.5,0.75) circle [radius=0.04];

				\node at (7.5,-1.1) {$x_2$};
				\node at (7.5,1.1) {$x_3$};
				\node at (9.1,0.3) {$x_{1}$};  
				\node at (10.5,0.3) {$x_{4}$};
				
				\node at (9.7,0.35) {$4$}; 
				\node at (8.4,0.65) {$4$};
				\node at (8.4,-0.65) {$4$};
				\node at (7.2,0) {$4$};

				\node at (7.1,-0.8) {$1$};
				\node at (7.1,0.8) {$6$};
				\node at (9.1,-0.35) {$2$};  
				\node at (10.6,-0.4) {$1$};

				\draw [fill, black](13,-0.75) --node {\midarrow}(13,0.75);  
				\draw [fill, black](14.5,0) --node {\midarrow}(13,-0.75);
				\draw [fill, black](14.5,0) --node {\midarrow}(13,0.75);

				\draw[fill] [fill] (13,-0.75) circle [radius=0.04];
				\draw[fill] [fill] (14.5,0) circle [radius=0.04];
				\draw[fill] [fill] (13,0.75) circle [radius=0.04];

				\node at (13,-1.1) {$x_2$};
				\node at (13,1.1) {$x_3$};
				\node at (14.6,0.3) {$x_{1}$};

				\node at (12.6,-0.8) {$1$};
				\node at (12.6,0.8) {$6$};
				\node at (14.6,-0.4) {$2$};

				\node at (13.9,0.65) {$4$};
				\node at (13.9,-0.65) {$4$};
				\node at (12.7,0) {$4$};  	
				
				\node at (8.6,-1.6) {$D$};
				\node at (13.7,-1.6) {$D^{\prime}$};	

			\end{scope}
		\end{tikzpicture}
		\caption{A $4-$edge weighted VEW graph $D$ containing an induced odd  cycle  $D^{\prime}$ of length $3$.}\label{fig.3}
	\end{figure}
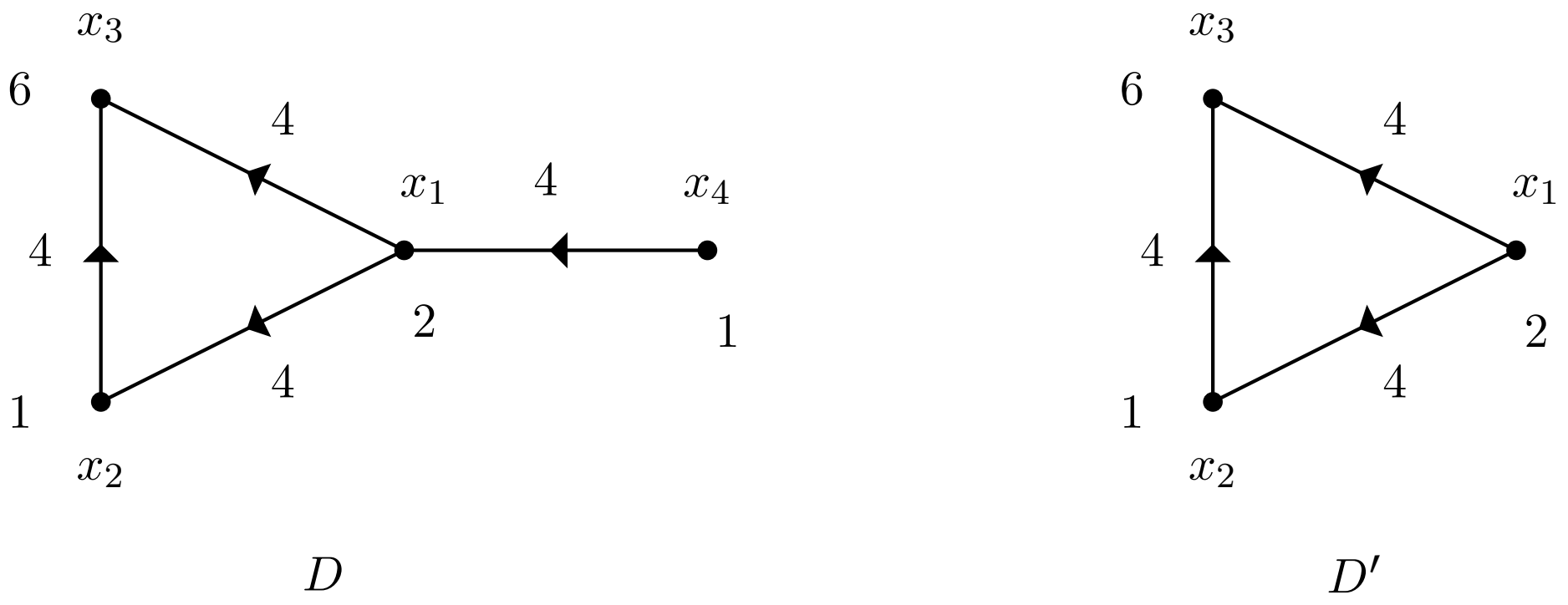

	\end{remark}

Now we see some applications of Proposition \ref{oddcycle} to  $ k-$edge weighted VEW graphs containing  induced  odd cycles.

\begin{theorem}\label{oddcycle2}
	Let $ D $ be a $ k-$edge weighted VEW graph such that each edge of $ D $ lies in some induced   odd cycle of it.
	Then $ V(D) $ is a strong vertex cover of $ D $ if and only
	if $ {I(D)}^{(s)} = {I(D)}^s $ for all $ s \geq 2. $

\end{theorem}

\begin{proof}
	If  $ V(D) $ is a strong vertex cover of $ D $, then by Lemma \ref{vc1}, $ {I(D)}^{(s)} = {I(D)}^s $ for all $ s \geq 2. $

	Assume that $ {I(D)}^{(s)} = {I(D)}^s $ for all $ s \geq 2. $ Suppose $ V (D) $ is not a strong vertex cover. By Lemma \ref{vc1}, we have $ N^+_D (V^*(D)) \neq V (D). $ Let $u \in   V(D)  \setminus N^+_D (V^*(D)).$
	
	\textbf{Case (1)} Suppose $u$ is not source in $D$. 
	
	Since $u$ is not source in $D$,  there exists some induced  odd cycle $D^{\prime}$ of $D$ such that $u  $ is not  source in $D^{\prime}$. Here $u \in   V(D^{\prime})  \setminus N^+_D (V^*(D))$. If $|V(D^{\prime})| = 2m+1$ for some $m$, then by Proposition \ref{oddcycle}, we get $ I(D)^{(m+1)} \neq I(D)^{m+1},$ which is a contradiction.

	\textbf{Case (2)} Suppose $u$ is source in $D$. 
	
By Proposition \ref{oddcycle}, we get $ I(D)^{(k+1)} \neq I(D)^{k+1},$ for some $k$ which is a contradiction.  	
\end{proof}

The following result is an immediate consequence of the above result.
\begin{corollary}\label{oddcycle3}
	Let $ D $ be a $ k-$edge weighted VEW odd cycle.
	Then $ V(D) $ is a strong vertex cover of $ D $ if and only
	if $ {I(D)}^{(s)} = {I(D)}^s $ for all $ s \geq 2. $

\end{corollary}


\begin{corollary}\label{clique.oddcycle.completegraph}
	Let $ D $ be a $ k-$edge weighted VEW graph whose underlying graph $ G $ is a clique
	sum of finite number of odd cycles and complete graphs. Then $ V(D) $ is a strong vertex cover of $ D $ if and only
	if $ {I(D)}^{(s)} = {I(D)}^s $ for all $ s \geq 2. $

\end{corollary}

\begin{proof}
	Since $ G $ is a clique
	sum of finite number of odd cycles and complete graphs, each edge of $G$ lies in some complete graph or odd cycle. In a complete graph, any three vertices form a triangle. Thus  
	each edge of complete graph lies in some induced odd cycle of length $3$.  This implies each edge of $ D $ lies in some induced   odd cycle of it.	Hence the proof follows from Theorem \ref{oddcycle2}.  	
\end{proof}

\begin{corollary}\label{m-partite graph}
	Let $ D $ be a $ k-$edge weighted VEW graph whose underlying graph G is a complete $m-$partite graph for some $m \geq 3$. Then $ V(D) $ is a strong vertex cover of $ D $ if and only
	if $ {I(D)}^{(s)} = {I(D)}^s $ for all $ s \geq 2. $

\end{corollary}

\begin{proof}
	Note that each edge of $G$ lies in some induced odd cycle  of length $3$. Therefore each edge of $ D $ lies in some induced   odd cycle of it.	Hence the proof follows from Theorem \ref{oddcycle2}.  	
\end{proof}

In the next result we see that presence of  certain induced naturally oriented path guarantees the failure in the equality of $3$rd ordinary and symbolic power of edge ideal of  $ k-$edge weighted VEW graph.

\begin{definition}
	A  path is naturally oriented if  all edges of path are oriented in one direction.	
\end{definition}       

\begin{lemma}\label{atmost}  
	Let $ D $ be a  $ k-$edge weighted VEW graph such that at most one edge is oriented into each vertex.
	Let	$D^{\prime}$ be an induced weighted naturally oriented path  of length $3$ of $D$ with  $V(D^{\prime}) = \{x_{i-1},x_i,x_{i+1},x_{i+2}\}$, $E(D^{\prime}) = \{ (x_{j},x_{j+1}) ~|~ i-1 \leq j \leq  i+1 \}$, $w(x_i) \neq k$ and $w(x_{i+1}) = k$.  Then $ {I(D)}^{(3)} \neq {I(D)}^3 $.           	
\end{lemma}

\begin{proof}
	Let $w_j = w(x_j)$ for  $x_j \in V(D^{\prime})$. Let $ C $ be a maximal strong vertex cover of $ D $.
	
\textbf{Case (1)}  Assume that  $ {\max\{k,w(x_{i})\}} \geq 2 {\min\{k,w(x_{i})\}} $.
	\vspace*{0.1cm}\\
	 	We claim $g= x_{i-1}^{\min\{k,w(x_{i-1})\}}x_i^{\max\{k,w(x_{i})\}}x_{i+1}^{2k}x_{i+2}^{\max\{k,w(x_{i+2})\}}  \in   {I(D)}^{(3)}$. 
	Suppose  $x_{i+2} \notin C$. Then for any   strong vertex cover $C^{\prime} \subseteq C,$ $x_{i+2} \notin C^{\prime}$ and so $x_{i+1}$  $ \in C^{\prime}$. Since $(x_{i+1},x_{i+2}) \in E(D),$ for each strong vertex cover $C^{\prime} \subseteq C,$ $ x_{i+2} \in N^+_{D}(x_{i+1}) \cap  {C^{\prime}}^c$ and hence $x_{i+1} \in L_1^D(C^{\prime})$. This implies $x_{i+1}^{\min\{k,w(x_{i+1})\}} =x_{i+1}^k \in I_{\subseteq C}.$ By Lemma \ref{edge}, $x_{i-1}^{\min\{k,w(x_{i-1})\}}x_i^{\max\{k,w(x_{i})\}} \in I_{\subseteq C}$. So  $ x_{i-1}^{\min\{k,w(x_{i-1})\}}x_i^{\max\{k,w(x_{i})\}}.(x_{i+1}^k)^2 \in ({I_{\subseteq C}})^{3}$. Hence $g \in ({I_{\subseteq C}})^{3}$. Suppose $x_{i+2} \in C$. By  definition of $D,$  $|N^-_{D}(x_{i+2})|=1$.  Since  $N^-_{D}(x_{i+2}) = \{x_{i+1}\} \nsubseteq V^*(D),$  by Remark \ref{strong},  we have $x_{i+2} \notin L^{D}_3(C)$. Thus by Lemma \ref{L3}, at least one element of $N_D(x_{i+2})$ does not belong to $C$.  
	Then for any   strong vertex cover $C^{\prime} \subseteq C,$ at least one element of $N_D(x_{i+2})$ does not belong to $C^{\prime}$ and so  $x_{i+2} \in C^{\prime}$. This implies $x_{i+2}^{\max\{k,w(x_{i+2})\}}  \in I_{\subseteq C}.$  By Lemma \ref{edge}, $ x_i^{\min\{k,w(x_{i})\}}x_{i+1}^k    \in I_{\subseteq C}$. So $(x_i^{\min\{k,w(x_{i})\}}x_{i+1}^{k})^2.x_{i+2}^{\max\{k,w(x_{i+2})\}}   \in ({I_{\subseteq C}})^{3}.$ Since   $ {\max\{k,w(x_{i})\}} \geq 2 {\min\{k,w(x_{i})\}} $, $g \in ({I_{\subseteq C}})^{3}$.   Similarly for any  maximal strong vertex cover $ C $  of $ D $, we can prove that $g \in ({I_{\subseteq C}})^{3}$. Therefore $g \in I(D)^{(3)}$. Notice that $g \notin I(D^{\prime})^{n+1}.$ Since $ \supp(g) = V(D^{\prime})$  and $D^{\prime}$ is an induced digraph of $D$, $g \notin I(D)^{3}.$  
Hence the result follows.		
	
\textbf{Case (2)} Assume that  $ {\max\{k,w(x_{i})\}} < 2 {\min\{k,w(x_{i})\}} $.	
\vspace*{0.1cm}\\
We claim $g= x_{i-1}^{\min\{k,w(x_{i-1})\}}x_i^{2 {\min\{k,w(x_{i})\}}}x_{i+1}^{2k}x_{i+2}^{\max\{k,w(x_{i+2})\}}  \in   {I(D)}^{(3)}$.  
If  $x_{i+2} \notin C$, then by the same argument as in Case 1,   $ x_{i-1}^{\min\{k,w(x_{i-1})\}}x_i^{\max\{k,w(x_{i})\}}.(x_{i+1}^k)^2 \in ({I_{\subseteq C}})^{3}$. Hence $g \in ({I_{\subseteq C}})^{3}$. If $x_{i+2} \in C$, then by the same argument as in Case 1, we have  $(x_i^{\min\{k,w(x_{i})\}}x_{i+1}^{k})^2.x_{i+2}^{\max\{k,w(x_{i+2})\}}   \in ({I_{\subseteq C}})^{3}.$ Hence $g \in ({I_{\subseteq C}})^{3}$.  By the similar argument as in Case 1, we can show that $g \in I(D)^{(3)} \setminus  I(D)^{3}.$  
Hence the result follows.			
\end{proof}

Next we see some applications of Lemma \ref{atmost} to some  $ k-$edge weighted VEW graphs. 

\begin{definition}
	A  cycle is naturally oriented if  all edges of cycle are oriented in clockwise direction. In a naturally oriented unicyclic graph, the cycle is naturally oriented and each edge of the tree connected with the cycle is oriented away from the cycle.	
\end{definition}


%

In the next result, we characterize the  $ k-$edge weighted VEW naturally oriented unicyclic graphs with a unique odd cycles for the equality of ordinary and symbolic powers of their edge
ideals.

\begin{theorem}\label{unicyclic}
	Let    $D$  be a $ k-$edge weighted VEW naturally oriented unicyclic graph with a unique odd cycle $C_{2n+1} = (x_1,\ldots,x_{2n+1})$. Then   $ I(D)^{(s)} = I(D)^s $ for all  $s \geq   2$  if and only if  $w(x) \neq k$ when $\deg_D(x)\geq 2 $ for all $x \in V(D)$. 
\end{theorem}

\begin{proof}
	Assume that $w(x) \neq k$ when $\deg_D(x)\geq 2 $ for all $x \in V(D)$. Then $ N_D^+(V^{*}(D)) = V(D) $. Hence by Lemma \ref{vc1},  $V(D)$ is a strong vertex cover, and   $ I(D)^{(s)} = I(D)^s $ for all $ s \geq 2 $.

	Now we assume that ${I(D)}^{(s)}={I(D)}^s $ for all $ s \geq 2.$  First we claim $w(x) \neq k$  for all  $x \in V(C_{2n+1})$. Suppose its not true.  Without loss of generality we can assume that  $w(x_1)=k.$  Here $N_D^-(x_2) = \{x_1\} \nsubseteq V^*(D)$. Thus $ x_2 \in  V (C_{2n+1}) \setminus N_D^+(V^*(D))$. Note that $x_2$ is not source in the induced odd cycle. Hence by Proposition \ref{oddcycle}, $ I(D)^{(n+1)} \neq I(D)^{n+1} $, which is a contradiction. So our claim follows.

	Now we claim $w(x) \neq k$ when $\deg_D(x)\geq 2 $ for all $x \in V(D)\setminus V(C_{2n+1})$. Suppose its not true. Then there exists some  $x_{i_t} \in   V(D)\setminus V(C_{2n+1})      $ such that   $\deg_D(x_{i_t}) \geq 2$ and $w(x_{i_t} )  = k $. Without loss of generality we can assume that $x_{i_t} $ is in some tree $T$ connected with $x_1$. As $T$ is a tree, there is only one path $P$ from $x_1 $ to $ x_{i_t} $. Let $P =  x_1x_{i_1} x_{i_2}\ldots x_{i_t}$ be that path whose length is $t$ and since $\deg_D(x_{i_t}) \geq 2$, there exists some $y_j \in N_D^+(x_{i_t})$. Without loss of generality we can assume that $t$ be the least integer such that $\deg_D(x_{i_t}) \geq 2$ and $w(x_{i_t} )  = k $. That means  $w(x_{i_1} )  \neq k,\ldots,w(x_{i_{t-1}} )  \neq k $ and $ w(x_{i_{t}} )  = 1 $. Note that $t \geq 1$.
	
	\textbf{Case (1)} Suppose $t =1 $.
	
	There exists  an induced weighted naturally oriented path $D^{\prime}$  of $D$   with  $V(D^{\prime}) = \{x_{2n+1},x_1,\\x_{i_1},y_j\}$, $E(D^{\prime}) = \{ (x_{2n+1},x_1),(x_{1},x_{i_1}),(x_{i_1},y_j) \}$, $w(x_1) \neq k$ and $w(x_{i_1}) = k$.

	\textbf{Case (2)} Suppose $t =2 $.
	
	There exists  an induced weighted naturally oriented path $D^{\prime}$  of $D$   with  $V(D^{\prime}) = \{x_1,x_{i_1},\\x_{i_2},y_j\}$, $E(D^{\prime}) = \{ (x_{1},x_{i_1}),(x_{i_1},x_{i_2}),(x_{i_2},y_j) \}$, $w(x_{i_1}) \neq k$ and $w(x_{i_2}) = k$.

	\textbf{Case (3)} Suppose $t \geq 3 $.
	
	There exists  an induced weighted naturally oriented path $D^{\prime}$  of $D$  with  $V(D^{\prime}) = \{x_{i_{t-2}},x_{i_{t-1}},\\x_{i_t},y_j\}$, $E(D^{\prime}) = \{(x_{i_{t-2}},x_{i_{t-1}}),(x_{i_{t-1}},x_{i_t}   ), (x_{i_t},y_j) \}$, $w(x_{i_{t-1}}) \neq k$ and $w(x_{i_t}) = k$.

	Thus by Lemma \ref{atmost}, for any $t \geq 1$, we have   $ {I(D)}^{(3)} \neq {I(D)}^3 $, which is a contradiction. Hence the claim follows.
\end{proof}

\begin{lemma}\label{vc3}    
	Let $D$ be a $k-$edge weighted  VEW   cycle. Then $V(D)$ is a strong vertex cover of $D$ if and only if $D$ is naturally oriented and all vertices of $D$  have weight $\neq  k$.
\end{lemma}

\begin{proof}
	Let $V(D) =\{x_1, x_2, \ldots , x_{2n+1}\}$.   
	
Assume that $V(D)$ is a strong vertex cover of $D$.

Suppose $D$ is not naturally oriented. That means there exist some source vertex in $D$.  So by Lemma \ref{vc2},  $V(D)$ is  not  a strong vertex cover of $D$, which is a contradiction. Therefore  $D$ is naturally oriented. Without loss of generality    take $E(D) = \{ (x_1,x_2),  (x_2,x_3), \ldots, (x_{2n-1}, x_{2n}), (x_{2n}, x_{2n+1}) \}$.    

Suppose some vertex of $D$ has weight $=k$. Without loss of generality, let that vertex is $x_1$. Here $N_D^-(x_2) = \{x_1\} \nsubset V^*(D)$. So $x_2 \in    V(D)  \setminus   N_D^+(V^{*}(D)) $. So by Lemma \ref{vc1},  $V(D)$ is  not  a strong vertex cover of $D$, which is a contradiction. Therefore  all vertices of $D$  have weight $\neq  k$.

If $D$ is naturally oriented and all vertices of $D$  have weight $\neq  k$, then $ N_D^+(V^{*}(D)) = V(D) $. So by Lemma \ref{vc1},  $V(D)$ is a strong vertex cover of $D$.  
\end{proof}

\begin{corollary}\label{cycle4}
	Let $ D $ be a  $k-$edge weighted  VEW naturally oriented  cycle.
	If each vertex of $D$  has  weight $\neq  k$, then    $ I(D)^{(s)} = I(D)^s $ for all  $s \geq   2$.    
\end{corollary}

\begin{proof}

	If each vertex of $D$  has  weight $\neq  k$, then by  Lemma \ref{vc3},  $V(D)$ is a strong vertex cover of $D$, and by Lemma \ref{vc1},  $ I(D)^{(s)} = I(D)^s $ for all $ s \geq 2 $.   
\end{proof}

\begin{corollary}\label{svc}    
	Let $D$ be a $k-$edge weighted  VEW   cycle.. Then  $D$ is naturally oriented and all vertices of $D$  have weight $\neq  k$ if and only if $ I(D)^{(s)} = I(D)^s $ for all  $s \geq   2$.
\end{corollary}

\begin{proof}

It follows from Corollary \ref{oddcycle3} and Lemma \ref{vc3}.    
\end{proof}


%
%

%
%

%

In the next result, if $ D $ is a $k-$edge weighted  VEW naturally oriented cycle of length $ n \neq 4 $ where at
least one vertex has  weight $\neq k$, we see that only the equality of $ 3 $rd ordinary and symbolic
power ensures that weight of each vertex $\neq k$.

\begin{theorem}\label{cycle1}
	Let $ D $ be a $k-$edge weighted  VEW naturally  oriented   cycle  whose underlying graph $G$ is $  C_n=(x_1,x_2,\ldots,x_n) ,$ where $n \neq 4$ and at least one vertex of $D$ has weight $\neq k$. Then all vertices of $D$  have weight $\neq k$ if and only if $ I(D)^{(3)} = I(D)^3 .$

\end{theorem}

\begin{proof}
	
	Here $V(D) = \{x_1,\ldots,x_{n} \}$. Let $w_i = w(x_i)$ for $x_i \in V(D).$ If all vertices of $D$  have weight $\neq k$, then by Corollary \ref{cycle4}, we have $ {I(D)}^{(3)} = {I(D)}^3.$	
	
	Now we assume that ${I(D)}^{(3)} = {I(D)}^3.$  
	Suppose some vertex of $D$ has weight $=k$. We know that at least one vertex of $D$ has non-trivial weight.
	Without loss of generality we can assume that $w(x_2)  \neq k$ and  $w(x_3)=k.$

	\textbf{Case (1)} Assume that $n \geq 5.$

	Then there exists  an induced $k$-edge weighted VEW naturally oriented path $D^{\prime}$ of $D$  with  $V(D^{\prime}) = \{x_{1},x_{2},x_{3},x_{4}\}$, $E(D^{\prime}) = \{(x_{1},x_{2}),(x_{2},x_{3}), (x_{3},x_{4}) \}$, $w(x_{2}) \neq k$ and $w(x_{3}) = k $. By Lemma \ref{atmost},  we have   $  {I(D)}^{(3)} \neq {I(D)}^3 $, which is a contradiction.

	\textbf{Case (2)} Assume that $n =3.$
	
	Note that  $ x_1 \in  V (C_{3}) \setminus N_D^+(V^+(D))$. By 
	Proposition \ref{oddcycle},   $x_1^{\max\{k,w(x_{1})\}}x_2^{\max\{k,w(x_{2})\}}x_3^k \in {I(D)}^{(2)} \setminus {I(D)}^2$. Then by Lemma \ref{edge} and Lemma \ref{cooper},  we have $(x_1^{\max\{k,w(x_{1})\}}x_2^{\max\{k,w(x_{2})\}}\\x_3^k)(x_1^{\min\{k,w(x_{1})\}}x_2^{\max\{k,w(x_{2})\}}) \in {I(D)}^{(3)} \setminus {I(D)}^3$, which is a contradiction.    
\end{proof}

In the next two results, we give necessary and sufficient condition for the equality of  ordinary and symbolic powers of   edge ideals of  $k-$edge weighted  VEW naturally oriented even cycles.

\begin{corollary}\label{evencycle1}
	Let $ D $ be a $k-$edge weighted  VEW naturally oriented even cycle   whose underlying graph is  $C_{n} = (x_1,\ldots,x_{n}),$  where $n \neq 4$ and at least one vertex of $D$ has non-trivial weight. Then   $ I(D)^{(s)} = I(D)^s $ for all  $s \geq   2$  if and only if  all vertices of $D$  have non-trivial weights.

\end{corollary} 

\begin{proof}
	If $ I(D)^{(s)} = I(D)^s $ for all  $s \geq   2$,  then by Theorem \ref{cycle1},  all vertices of $D$  have non-trivial weights.	
	If  all vertices of $D$  have non-trivial weights,	
	then by Corollary \ref{cycle4},  we have $ I(D)^{(s)} = I(D)^s $ for all  $s \geq   2$.    
\end{proof}

In the next result, we characterize the  $k-$edge weighted  VEW naturally oriented even cycles of length $ 4 $ for the equality of ordinary and symbolic powers of their edge
ideals.
\begin{proposition}\label{evencycle2}
	Let $ D $ be a $k-$edge weighted  VEW naturally oriented even cycle  whose underlying graph is  $C_{4} = (x_1,x_2,x_3,x_{4})$  and at least one vertex of $D$ has  weight $\neq k$. Then $ I(D)^{(s)} = I(D)^s $ for all $s \geq 2$   if and only if $D$ satisfies one of the following conditions:
	\begin{enumerate}
		\item	all vertices of $D$  have weight $\neq k$,
		
		\item one vertex of $D$  has weight $\neq k$,

		\item only two non-consecutive vertices of $D$  have weight $\neq k$.

	\end{enumerate}

\end{proposition}

\begin{proof}
	Let $I = I(D)$.	If  $D$  satisfies $ (1), $ then by Corollary \ref{cycle4}, we have  $ I^{(s)} = I^s $ for all  $s \geq   2$.

	If  $D$  satisfies $ (2) $ (see Figure \ref{fig.1}),  then   $I= I(D)  = ( x_1^kx_2^{\max\{k,w(x_{2})\}},x_2^kx_3^k,x_3^kx_4^k,x_4^kx_1^k   )$.
	\begin{figure}[!ht]
		\begin{tikzpicture}[scale=1.5]
			\begin{scope}[ thick, every node/.style={sloped,allow upside down}] 
				\definecolor{ultramarine}{rgb}{0.07, 0.04, 0.56} 
				\definecolor{zaffre}{rgb}{0.0, 0.08, 0.66}   
				\draw[fill, black] (0,0) --node {\midarrow}(0,2);
				\draw[fill, black] (0,2) --node {\midarrow}(2,2);
				\draw[fill, black] (2,2) --node {\midarrow}(2,0);
				\draw[fill, black] (2,0) --node {\midarrow}(0,0);
				\draw [fill] [fill] (0,0) circle [radius=0.04];
				\draw[fill] [fill] (2,0) circle [radius=0.04];
				\draw[fill] [fill] (2,2) circle [radius=0.04];
				\draw[fill] [fill] (0,2) circle [radius=0.04];
				
				\node at (-0.4,0) {$x_1$};
				\node at (2.4,0) {$x_4$};
				\node at (2.4,2) {$x_3$};
				\node at (-0.4,1.9) {$x_{2}$}; 
				
				\node at (0,-0.4) {$k$};
				\node at (2,-0.4) {$k$};
				\node at (2,2.5) {$k$};
				\node at (0,2.5) {$w_2 \neq  k$};

					\node at (1,-0.4) {$k$};
					\node at (1,2.4) {$k$};
					\node at (2.4,1) {$k$};
					\node at (-0.4,1) {$k$};

			\end{scope}
		\end{tikzpicture}
		\caption{A  $k-$edge weighted  VEW  even cycle  of length $4$.}\label{fig.1}

	\end{figure}
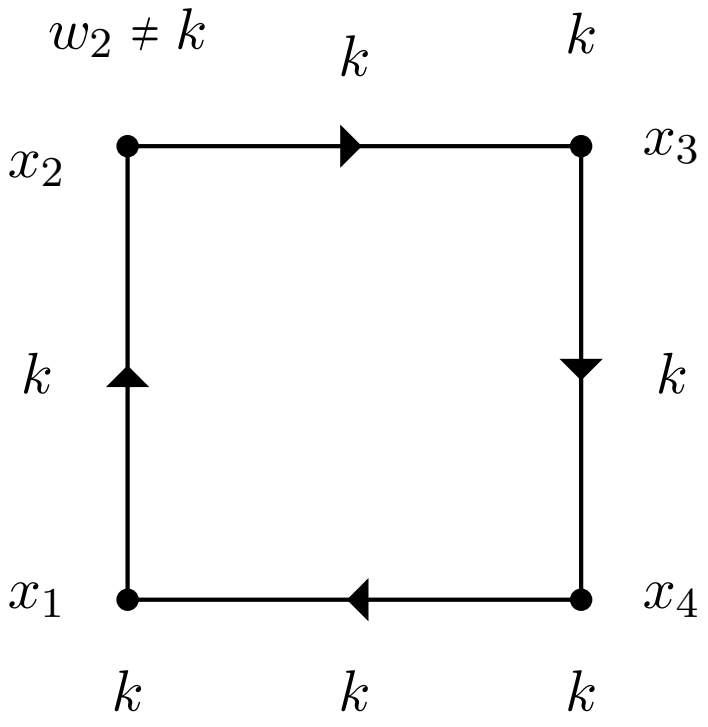	
Here $V^*(D) = \{x_2\}$.	Since  $N_D^-(x_2)    \cap  V^*(D) = \phi,$  by Remark \ref{s.v.1},  $ V(D) $ is not a
	strong vertex cover of $D.$ The vertex covers of $D$ except $V(D)$ are $C_1= \{x_1, x_3\}$, $C_2 = \{x_2, x_4\},$ $C_3 = \{x_2, x_3, x_4  \},$ $C_4 =\{x_1, x_2, x_4  \},$ $C_5 =\{x_1, x_3, x_4  \}$ and $C_6 =\{x_1, x_2, x_3  \} .$
	Consider  $C_1 =\{ x_1,x_3   \}$.    
	Here $ x_2 \in N_D^+(x_1) \cap  C_{1}^c$ and $ x_4 \in N_D^+(x_3) \cap  C_{1}^c$. So $L_1^D(C_1) = \{x_1,x_3\} .$  Note that $C_1$ is minimal and by Lemma \ref{MV}, $C_1$ is strong.    
	Hence $I_{C_{1}} =( x_1^k,x_3^k).$        
	By the same argument we can prove that  $C_2 $ is strong and   $I_{C_{2}} =(x_2^{\min\{k,w(x_{2})\}},x_4^k).$  Consider  $C_3 = \{x_2, x_3, x_4  \}.$
	Here $ x_1 \in  N_D^+(x_4) \cap C_{3}^c$,  $  N_D^+(x_2) \cap C_3^c  =  \phi $ and   $  N_D^+(x_3) \cap  C_3^c  =  \phi$. So $L_1^D(C_3) = \{x_4\} .$ Here $ x_1 \in N_D^-(x_2) \cap  C_3^c$ and $   N_D^-(x_3) \cap   C_3^c=  \phi.$ Thus $L_2^D(C_3) = \{x_2\}$ and $L_3^D(C_3) = \{x_3\}.$ Since  $ x_2 \in N_D^-(x_3) \cap V^*(D) \cap L_2^D(C_{3}),$    $C_{3}$ is strong. Hence we have $I_{C_{3}} =( x_2^{\max\{k,w(x_{2})\}},x_3^{\max\{k,w(x_{3})\}}, x_{4}^{\min\{k,w(x_{4})\}} )=( x_2^{\max\{k,w(x_{2})\}},x_3^k, x_{4}^k )$. Consider  $C_4 = \{x_1, x_2, x_4  \}.$
	By Lemma \ref{L3}, $L_3^D(C_4) = \{x_1\}.$ Since  $N_D^-(x_1) = \{x_4\}   \nsubseteq  V^*(D),$ by Remark \ref{s.v.1},  $C_{4}$ is not strong.
	By the same argument we can prove that  $C_5 $ and $C_6 $ are not strong.
	%
	Thus $C_1,C_2$ and $C_3$ are the only strong vertex covers of $D.$ Note that $C_3$ is not a  minimal vertex cover of $ D .$ So $ V(D) $ is neither a
	strong vertex cover of $ D $ nor
	$ D $ has the minimal-strong property.
	We claim that    	    
	$ I^{(s)} = I^s $ for all $s \geq 2.$
	
	By  Lemma \ref{cooper}, we have     $I^{(s)} =  (( x_2^{\max\{k,w(x_{2})\}},x_3^k, x_{4}^k )\cap(x_2^{\min\{k,w(x_{2})\}}, x_4^k) )^s \bigcap (x_1^k, x_3^k)^s =  (x_2^{\max\{k,w(x_{2})\}},x_2^{\min\{k,w(x_{2})\}}x_3^k,x_4^k)^s \cap (x_1^k, x_3^k)^s.$ Let $\bar{m} \in \mathcal{G}(I^{(s)} )$. Then $\bar{m} = \lcm(m_1,m_2)$ for some $m_1 \in \mathcal{G}((x_2^{\max\{k,w(x_{2})\}},x_2^{\min\{k,w(x_{2})\}}x_3^k,x_4^k)^s )$ and $m_2 \in \mathcal{G}((x_1^k, x_3^k)^s  ).$  
	Thus  $ m_1 =  (x_2^{\max\{k,w(x_{2})\}})^{a_1 } (x_2^{\min\{k,w(x_{2})\}}x_3^k)^{a_2}(x_4^k)^{a_3}   $ and  $ m_2 =  (x_1^k)^{b_1 } (x_3^k)^{b_2}  $ for some $a_i, b_i \geq 0$ with  $a_1 + a_2 +a_3 = s$ and $b_1 + b_2   = s.$
	
	\textbf{Case (1)} Assume that $b_2 \leq a_2 .$ Then $b_1 \geq a_1 + a_3.$\\
	Thus $\bar{m} = \lcm(m_1,m_2) = (x_2^{\max\{k,w(x_{2})\}})^{a_1 } (x_2^{\min\{k,w(x_{2})\}}x_3)^{a_2}(x_4)^{a_3} (x_1)^{b_1 }=\\ (x_1x_2^{\max\{k,w(x_{2})\}})^{a_1 } (x_2^{\min\{k,w(x_{2})\}}x_3)^{a_2}(x_4x_1)^{a_3} (x_1)^{b_1 - (a_1 + a_3)}.$
	Hence $\bar{m} \in I^{a_1 +a_2 +a_3} = I^s.$\\
	\textbf{Case (2)} Assume that $b_2 > a_2 .$\\
	Thus $\bar{m} = \lcm(m_1,m_2) = (x_2^{\max\{k,w(x_{2})\}})^{a_1 } (x_2^{\min\{k,w(x_{2})\}}x_3)^{a_2}(x_4)^{a_3}(x_3)^{b_2 -a_2} (x_1)^{b_1 }$.
	Here $b_2 - a_2 + b_1 =  s- a_2 =a_1 + a_3.$ Note that $x_2^{\max\{k,w(x_{2})\}}$ can pair up with $x_1$ to get some element of $\mathcal{G}(I)$. Also $x_2^{\max\{k,w(x_{2})\}}$ can pair up with $x_3$ to get a  multiple of some element of $\mathcal{G}(I)$. Similarly $x_4$ can pair up with $x_3$ or $x_1$ to get some element of   $\mathcal{G}(I)$. Thus   
	$(x_2^{\max\{k,w(x_{2})\}})^{a_1 } (x_4)^{a_3}(x_3)^{b_2 -a_2} (x_1)^{b_1 }$ can be expressed as a multiple of product of $a_1 + a_3$ elements of $\mathcal{G}(I)$.  Therefore $\bar{m} \in I^{ (a_1 + a_3)+a_2} = I^s.$
	Hence the claim follows.

  Now assume  $D$  satisfies $ (3). $ Here two non-consecutive vertices of $D$  have non-trivial weights. Without loss of generality we can assume that $w(x_2) \neq k$ and $w(x_4) \neq k.$ Then $I=(x_1^kx_2^{\max\{k,w(x_{2})\}},x_2^{\min\{k,w(x_{2})\}}x_3^k,x_3^kx_4^{\max\{k,w(x_{4})\}},x_4^{\min\{k,w(x_{4})\}}x_1^k)$ and by the similar argument as in (2), we get that
	$I^{(s)} = (x_1^k,x_3^k)^s \bigcap  ((x_2^{\max\{k,w(x_{2})\}},x_3^k,x_4^{\min\{k,w(x_{4})\}})\cap(x_2^{\min\{k,w(x_{2})\}}, x_4^{\min\{k,w(x_{4})\}}) )^s \bigcap ((x_1^k,x_2^{\min\{k,w(x_{2})\}},x_4^{\max\{k,w(x_{4})\}})\cap(x_2^{\min\{k,w(x_{2})\}},\\ x_4^{\min\{k,w(x_{4})\}}) )^s = (x_1^k,x_3^k )^s \cap  (x_2^{\max\{k,w(x_{2})\}},x_2^{\min\{k,w(x_{2})\}}x_3^k,x_4^{\min\{k,w(x_{4})\}})^s \cap (x_2^{\min\{k,w(x_{2})\}},\\ x_1^kx_4^{\min\{k,w(x_{4})\}}, x_4^{\max\{k,w(x_{4})\}})^s.$  We claim  that $I^{(s)}   \subseteq I^s.$\\
	We prove this by induction on $s.$ The case for $s=1$ is trivial. Let $\bar{m} \in \mathcal{G}(I^{(s)} )$. Then $\bar{m} = \lcm(m_1,m_2,m_3)$ for some $m_1 \in \mathcal{G}((x_1^k,x_3^k)^s  )$, $m_2 \in \mathcal{G}((x_2^{\max\{k,w(x_{2})\}},x_2^{\min\{k,w(x_{2})\}}x_3^k,\\x_4^{\min\{k,w(x_{4})\}})^s)$ and $m_3 \in \mathcal{G}((x_2^{\min\{k,w(x_{2})\}}, x_1^kx_4^{\min\{k,w(x_{4})\}}, x_4^{\max\{k,w(x_{4})\}})^s  ).$ Thus  $ m_1 =  (x_1^k)^{a_1 } (x_3^k)^{a_2}   $, $ m_2 =  (x_2^{\max\{k,w(x_{2})\}})^{b_1 } (x_2^{\min\{k,w(x_{2})\}}x_3^k)^{b_2}(x_4)^{b_3}   $ and  $ m_3 =  (x_2^{\min\{k,w(x_{2})\}})^{c_1 }\\ (x_1^kx_4^{\min\{k,w(x_{4})\}})^{c_2}(x_4^{\max\{k,w(x_{4})\}})^{c_3}  $ for some $a_i, b_i,c_i \geq 0$ with  $a_1 + a_2  = s,$ $b_1 + b_2 + b_3 = s$ and    $c_1 + c_2 +c_3  = s.$  
	\vspace*{0.1cm}\\	
	\textbf{Case (1)} Assume that $a_1 \neq 0.$
	
	If $b_3 \neq 0,$ then $\bar{m}$ is divisible by $x_1^kx_4^{\min\{k,w(x_{4})\}}$ and observe that $\frac{\bar{m}}{x_1x_4^{\min\{k,w(x_{4})\}}}$ $ \in  (x_1^k,x_3^k )^{s-1} \cap  (x_2^{\max\{k,w(x_{2})\}},x_2^{\min\{k,w(x_{2})\}}x_3^k,x_4^{\min\{k,w(x_{4})\}})^{s-1}\\ \cap (x_2^{\min\{k,w(x_{2})\}}, x_1^kx_4, x_4^{w_4})^{s-1}=I^{(s-1)}.$ Hence by induction hypothesis	$\frac{\bar{m}}{x_1^kx_4^{\min\{k,w(x_{4})\}}}$ $ \in  I^{s-1}$ and so $\bar{m} \in I^s.$
	
	If $b_2 \neq 0,$ then $\bar{m}$ is divisible by $x_2^{\min\{k,w(x_{2})\}}x_3$ and notice that $\frac{\bar{m}}{x_2^{\min\{k,w(x_{2})\}}x_3^k}$ $ \in  (x_1^k,x_3^k )^{s-1} \cap  (x_2^{\max\{k,w(x_{2})\}},x_2^{\min\{k,w(x_{2})\}}x_3^k,x_4^{\min\{k,w(x_{4})\}})^{s-1} \cap (x_2^{\min\{k,w(x_{2})\}}, x_1^kx_4^{\min\{k,w(x_{4})\}},\\ x_4^{\max\{k,w(x_{4})\}})^{s-1}=I^{(s-1)}.$ Hence by induction hypothesis	$\frac{\bar{m}}{x_2^{\min\{k,w(x_{2})\}}x_3^k}$ $ \in  I^{s-1}$ and so $\bar{m} \in I^s.$
	
	Now we assume $b_3=b_2=0.$ Then $b_1=s$ and  $\lcm(m_1,m_2) \in I^s.$ So $\bar{m} \in I^s.$ 
	
	\textbf{Case (2)} Assume that $a_1 = 0.$
	Then $a_2=s$ and  $\lcm(m_1,m_3) \in I^s.$ Hence $\bar{m} \in I^s.$
	\vspace*{0.1cm}\\
	Next we prove the converse part. Let us assume that $ I^{(s)} = I^s $ for all  $s \geq   2$. Suppose none of $ (1), $ $ (2)  $ and $(3)$ is true. Then $D$ must satisfy one of the following conditions:
	
	\item [(a)]	only two consecutive vertices of $D$  have non-trivial weights,
	
	\item [(b)] only three  vertices of $D$  have non-trivial weights.
	
	\item [(a)]	Assume that $D$ has only two consecutive vertices with weight $\neq k$. Without loss of generality we can assume that $w(x_2) \neq k$ and $w(x_3) \neq k.$ Then $I=(x_1x_2^{\max\{k,w(x_{2})\}},x_2x_3^{w_3},\\x_3x_4,x_4x_1)$ and by the similar argument as in (2), we find that	
	$I^{(3)} =  ((x_1,x_3^{w_3},x_4)\\\cap(x_1, x_3) )^3  \bigcap ((x_2^{\max\{k,w(x_{2})\}},x_3^{w_3},x_4)\cap(x_2, x_4) )^3 =  (x_1,x_3^{w_3},x_3x_4)^3 \cap (x_2^{\max\{k,w(x_{2})\}},x_2x_3^{w_3},\\x_4)^3.$ Observe that $x_1x_2x_3^{w_3}x_4^2 \in I^{(3)} \setminus I^3$, which is a contradiction.  
	
	\item [(b)]	Assume that $D$ has only three  vertices with weight $\neq k$. Without loss of generality we can assume that $w(x_2) \neq k,$ $w(x_3) \neq k$ and $w(x_4) \neq k.$
	Then $I=(x_1^kx_2^{\max\{k,w(x_{2})\}},x_2^{\min\{k,w(x_{2})\}}\\
	x_3^{\max\{k,w(x_{3})\}},x_3^{\min\{k,w(x_{3})\}}x_4^{\max\{k,w(x_{4})\}},x_4^{\min\{k,w(x_{4})\}}x_1^k)$ and by the similar argument as
	 in (2), we find that	$I^{(2)} =  ((x_1^k,x_3^{\max\{k,w(x_{3})\}},x_4^{\max\{k,w(x_{4})\}})\cap(x_1^k, x_3^{\min\{k,w(x_{3})\}}) )^2 \bigcap ((x_1^k,\\
	x_2^{\min\{k,w(x_{2})\}},x_4^{\max\{k,w(x_{4})\}})\cap(x_2^{\min\{k,w(x_{2})\}}, x_4^{\min\{k,w(x_{4})\}}) )^2 \bigcap ((x_2^{\max\{k,w(x_{2})\}},x_3^{\max\{k,w(x_{3})\}},\\x_4^{\min\{k,w(x_{4})\}})\cap(x_2^{\min\{k,w(x_{2})\}}, x_4^{\min\{k,w(x_{4})\}}) )^2 =  (x_1^k,x_3^{\max\{k,w(x_{3})\}},x_3^{\min\{k,w(x_{3})\}}x_4^{\max\{k,w(x_{4})\}})^2\\ \cap (x_2^{\min\{k,w(x_{2})\}},x_1^kx_4^{\min\{k,w(x_{4})\}},x_4^{\max\{k,w(x_{4})\}})^2 \cap  (x_2^{\max\{k,w(x_{2})\}},x_2^{\min\{k,w(x_{2})\}}x_3^{\max\{k,w(x_{3})\}},\\
	x_4^{\min\{k,w(x_{4})\}})^2.$ Notice that $x_1^kx_2^{\min\{k,w(x_{2})\}}x_3^{\min\{k,w(x_{3})\}}x_4^{\max\{k,w(x_{4})\}} \in I^{(2)} \setminus I^2$, which is a contradiction. Hence the proof follows.    
\end{proof}

\section{Comparing symbolic powers  of $ k-$edge weighted VEW Graphs}


In this section, we show that the symbolic powers of edge ideals of a $k-$edge weighted VEW graph $ D $ and the new $ k -$edge weighted VEW graph $ D^{\prime} $ obtained from $D$ after replacing both the weights of vertices of $V^*$ which are sinks and weights of vertices of $V^o$ by weight $k$, behave in a similar way. We see that using the symbolic powers of edge ideals of one class of $k-$edge weighted VEW graphs, we can compute the symbolic powers of edge ideals of another class of $k-$edge weighted VEW graphs.

\begin{notation} \label{phi.}    
	Let $ D $ be a  $k-$edge weighted VEW graph,  where  $ U_1 \subseteq V^{*}(D)  $, i.e.,  $ U_1  $ is  the set of sink vertices with weight $> k$ and $ U_2 = V^o(D)  $, i.e., $U_2$ is  the set of source vertices with weight $< k$. Let $U = U_1 \cup U_2$ and 
	 $ w_j =w(x_j) $  if $ x_j \in U .$ Let $ D^{\prime} $ be the  weighted oriented graph obtained from  $D$ after replacing  $ w_j $ by $ w_j = k  $  if $ x_j \in U .$ 	Let $ V(D) = V(D^{\prime}) = V = \{x_1,\ldots,x_n\}. $
	Let $R=k[x_1,\ldots,x_n]=$  $\displaystyle{{\bigoplus_{d=0}^{\infty}}R_d}$ be the standard graded polynomial ring.  Consider the subalgebra of $R$ as $R^{\prime}=k[y_1,\ldots,y_n]$, where  $y_j = x_j $ if $x_j \notin U  $  or  $y_j = x_j^k$  if  $ x_j \in U  $  for $1 \leq j \leq n$.    Consider the map
	\begin{align*}
		\Phi : R^{\prime} \longrightarrow R ~ \mbox{where}  ~ x_j \longrightarrow x_j ~ \mbox{if} ~ x_j \notin U  \mbox{and} ~ x_j^k \longrightarrow x_j^{w_j}~  \mbox{if}  ~ x_j \in U .
	\end{align*}
\end{notation}

Here $ \Phi $ is an injective homomorphism of $ k- $algebras.
The next two lemma's are very important to prove our result in Theorem \ref{sym.theorem.1}.    

\begin{lemma}\label{strong}
	Let $D,$ $D^{\prime}$ and $\Phi$ are same as defined in Notation \ref{phi.}. Then $C$ is a strong vertex cover of $D$  if and only if $C$ is a strong vertex cover of $D^{\prime}$.  
\end{lemma}

\begin{proof}
	Since $D$ and $D^{\prime}$ have the same underlying graph, 
	$C$ is a vertex cover of $D$ 	if and only if $C$ is a vertex cover of $D^{\prime}$. Now consider $C$ to be a  vertex cover of both $D$ and $D^{\prime}.$
	Here $D$ and $D^{\prime}$ have the same orientation on edges. Thus 
	$L_i^D(C)$	$=$ $L_i^{D^{\prime}}(C)$  for $1 \leq i \leq 3$. This implies $C \setminus L_1^D(C)$  	$=$ $C \setminus L_1^{D^{\prime}}(C)$.
	Since each element of $U_1$ is sink, $N_{D}^-(x) \cap U_1 =  \phi$ for $x \in V \setminus U_1.$ Since two adjacent vertices can not be sink vertices, $N_{D}^-(x) \cap U_1 =  \phi$ for $x \in  U_1.$  Hence for each $ x \in C  $,    $N_{D}^-(x) \cap U_1 =  \phi$.        
	Note that $V^*(D)\setminus  U_1 =     V^*(D^{\prime}).$ Since $D$ and $D^{\prime}$ have the same orientation on edges, $N_{D}^-(x)  =  N_{D^{\prime}}^-(x)$ for each $x \in C.$
	Thus for each $ x \in C  $, $N_{D}^-(x) \cap V^*(D) =N_{D}^-(x) \cap [V^*(D)\setminus  U_1] =  N_{D^{\prime}}^-(x) \cap [V^*(D)\setminus  U_1] =  N_{D^{\prime}}^-(x) \cap  V^*(D^{\prime}).$
	Therefore for each $ x \in $ $L_3^D(C) =$  $L_3^{D^{\prime}}(C),$  we have  $N_{D}^-(x) \cap V^*(D)\cap [C\setminus {L_1^D{(C)}} ] =  N_{D^{\prime}}^-(x) \cap  V^*(D^{\prime})\cap [C\setminus {L_1^{D^{\prime}}{(C)}} ]$ and  $N_{D}^-(x) \cap V^*(D)\cap [C\setminus {L_1^{D}{(C)}} ] \neq \phi $ if and only if $  N_{D^{\prime}}^-(x) \cap  V^*(D^{\prime})\cap [C\setminus {L_1^{D^{\prime}}{(C)}} ]\neq \phi$.  
	Hence by Remark \ref{s.v.1}, $C$ is a strong vertex cover of $D$ 	if and only if $C$ is a strong vertex cover of $D^{\prime}$.  
\end{proof}

\begin{lemma}\label{intersections}
	Let $D,$ $D^{\prime}$ and $\Phi$ are same as defined in Notation \ref{phi.}. 
	Let   ${I}$ and $\tilde{I}$ be the edge ideals of   $D$ and $D^{\prime},$  respectively.  Let $C_{1_1},\ldots,C_{{r}_1}$ are the maximal strong vertex covers of both $ D $ and $ D^{\prime}.$         
	Let $C_{i_2},\ldots,C_{i_{t_i}}$ are the strong vertex covers of both $ D $ and $ D^{\prime} $ such that $C_{i_j}  \subset C_{i_1} $ for $2 \leq j \leq t_i$  and $1 \leq i \leq r.$ Let  ${I}_{C_{i_j}}$  and  $\tilde{I}_{C_{i_j}}     $ are the irreducible ideals associated to $ C_{i_j} $. Then
	$$\Phi(\tilde{I}_{C_{i_1}}  \cap \tilde{I}_{C_{i_2}} \cap   \cdots \cap  \tilde{I}_{C_{i_{t_i}}}    ) = {I}_{C_{i_1}}  \cap {I}_{C_{i_2}} \cap   \cdots \cap  {I}_{C_{i_{t_i}}}   ~\mbox{for} ~ 1 \leq i \leq r.$$
	
	Moreover, every element of $ \mathcal{G}( ({I}_{C_{1_1}}  \cap {I}_{C_{1_2}} \cap   \cdots \cap  {I}_{C_{1_{t_1}}})^s       )$ is of the form $$\displaystyle{ (\prod_{x_j} x_j^{d_{j_1}} | x_j \in V \setminus U)(\prod_{x_m} (x_m^{w_m})^{e_{k_1}} | x_m \in  U)} \mbox{~for some    $d_{j_1},e_{k_1} \geq  0.$}$$
\end{lemma}

\begin{proof}
	First we claim that  $       \Phi(\tilde{I}_{C_{1_1}}  \cap \tilde{I}_{C_{1_2}} \cap   \cdots \cap  \tilde{I}_{C_{1_{t_1}}}) =   {I}_{C_{1_1}}  \cap {I}_{C_{1_2}} \cap   \cdots \cap  {I}_{C_{1_{t_1}}}.    $	
	Consider any strong  vertex cover $C_{1_i}$ of both $D$ and $D^{\prime}.$ From the proof of Lemma \ref{strong},
	$L_p^D(C_{1_i})$	$=$ $L_p^{D^{\prime}}(C_{1_i})$  for $1 \leq p \leq 3$. Notice that  $N_{D}^+(x) = N_{D^{\prime}}^+(x)  = \phi $ for each $x \in U_1$. So   $L_1^{D}(C_{1_i}) \cap U_1 = L_1^{D^{\prime}}(C_{1_i}) \cap U_1 = \phi$. This implies  $ U_1 \subseteq  L_2^{D}(C_{1_i}) \cup L_3^{D}(C_{1_i}) = L_2^{D^\prime}(C_{1_i}) \cup L_3^{D^\prime}(C_{1_i})  $.
	Note that  $N_{D}^-(x) = N_{D^{\prime}}^-(x)  = \phi $ for each $x \in U_2$. If $x \in U_2$, by Remark \ref{s.v.1}, $x \in L_3^{D}(C_{1_i}) = L_3^{D^\prime}(C_{1_i})$. 	So   $L_3^{D}(C_{1_i}) \cap U_2 = L_3^{D^{\prime}}(C_{1_i}) \cap U_2 = \phi$.
	Also,  $L_2^{D}(C_{1_i}) \cap U_2 = L_2^{D^{\prime}}(C_{1_i}) \cap U_2 = \phi$. That implies $ U_2 \subseteq  L_1^{D}(C_{1_i})  = L_1^{D^\prime}(C_{1_i})   $. Thus by definition   
  $ {I}_{C_{1_i}} = (\{x_j^{\min\{k, w(x_j)\}}~|~x_j \in L_1^{D}(C_{1_i})   \}   \cup \{x_j^{\max\{k, w(x_j)\}}~|~x_j \in [L_2^{D}(C_{1_i}) \cup L_3^{D}(C_{1_i})] \}  ) =    (\{x_j^{\min\{k, w(x_j)\}}~|~x_j \in L_1^{D}(C_{1_i}) \setminus U_2  \} \cup \{x_j^{w(x_j)}~|~ x_j \in U_2 \}  \cup \{x_j^{\max\{k, w(x_j)\}}~|~x_j \in [L_2^{D}(C_{1_i}) \cup L_3^{D}(C_{1_i})] \setminus U_1 \}  \cup \{x_j^{w(x_j)}~|~ x_j \in U_1 \})=    (\{x_j^{\min\{k, w(x_j)\}}~|~x_j \in L_1^{D}(C_{1_i}) \setminus U_2  \}   \cup \{x_j^{\max\{k, w(x_j)\}}~|~x_j \in [L_2^{D}(C_{1_i}) \cup L_3^{D}(C_{1_i})] \setminus U_1 \}  \cup \{x_j^{w(x_j)}~|~ x_j \in U \})$.
	\vspace*{0.2cm}\\
	Similarly, 		$ \tilde{I}_{C_{1_i}} = (\{x_j^{\min\{k, w(x_j)\}}~|~x_j \in L_1^{D^\prime}(C_{1_i})   \}   \cup \{x_j^{\max\{k, w(x_j)\}}~|~x_j \in [L_2^{D^\prime}(C_{1_i}) \cup L_3^{D^\prime}(C_{1_i})] \}  ) =    (\{x_j^{\min\{k, w(x_j)\}}~|~x_j \in L_1^{D^\prime}(C_{1_i}) \setminus U_2  \} \cup \{x_j^k~|~ x_j \in U_2 \}  \cup \{x_j^{\max\{k, w(x_j)\}}~|~x_j \in [L_2^{D^\prime}(C_{1_i}) \cup L_3^{D^\prime}(C_{1_i})] \setminus U_1 \}  \cup \{x_j^k~|~ x_j \in U_1 \})=    (\{x_j^{\min\{k, w(x_j)\}}~|~x_j \in L_1^{D^\prime}(C_{1_i}) \setminus U_2  \}   \cup \{x_j^{\max\{k, w(x_j)\}}~|~x_j \in [L_2^{D^\prime}(C_{1_i}) \cup L_3^{D^\prime}(C_{1_i})] \setminus U_1 \}  \cup \{x_j^k~|~ x_j \in U \})$.
	\vspace*{0.2cm}\\	 
	Note that $ \Phi(\tilde{I}_{C_{1_i}})  = {I}_{C_{1_i}} $ for $1 \leq i \leq t_1.$	 By Lemma \ref{atiyah},  we have $\Phi(\tilde{I}_{C_{1_1}}  \cap \tilde{I}_{C_{1_2}} \cap   \cdots \cap  \tilde{I}_{C_{1_{t_1}}}    ) \subseteq \Phi(\tilde{I}_{C_{1_1}})  \cap \Phi(\tilde{I}_{C_{1_2}}) \cap   \cdots \cap  \Phi(\tilde{I}_{C_{1_{t_1}}}    ) = {I}_{C_{1_1}}  \cap {I}_{C_{1_2}} \cap   \cdots \cap  {I}_{C_{1_{t_1}}} $.
	\vspace*{0.2cm}\\	
	Let $ f \in \mathcal{G}({I}_{C_{1_1}}  \cap {I}_{C_{1_2}} \cap   \cdots \cap  {I}_{C_{1_{t_1}}}).$ Then 
	$f= \lcm (f_1,f_2,\ldots,f_{t_1})$ for some  $f_i \in \mathcal{G}({I}_{C_{1_i}}  )$ where $1 \leq i \leq t_1.$
	Here  each $ f_i $ involves only one variable. Fix any $i \in [t_1]$. If $f_i$ involves the variable $x_l,$ then 
	\begin{equation*}  
		f_i= 
		\begin{cases}
			&x_l^{\min{\{k,w(x_l)\}}} 
			\vspace*{0.2cm}~\mbox{if}~  x_l \in  L_1^{D}(C_{1_i})  \setminus U_2 \\
			&x_l^{w(x_l)} 
			\vspace*{0.2cm}~\mbox{if}~  x_l \in  U_2 \\
			&x_l^{\max{\{k,w(x_l)\}}}   ~\mbox{if}~  x_l \in [L_2^{D}(C_{1_i}) \cup L_3^{D} (C_{1_i})] \setminus U_1\vspace*{0.2cm}\\
			&x_l^{w(x_l)}  ~\mbox{if}~  x_l \in  U_1       
		\end{cases}
	\end{equation*}
	
		\begin{equation*}  
		~~~~~= 
  \begin{cases}
	&x_l^{\min{\{k,w(x_l)\}}} 
	\vspace*{0.2cm}~\mbox{if}~  x_l \in  L_1^{D}(C_{1_i})  \setminus U_2 \\
	&x_l^{\max{\{k,w(x_l)\}}}   ~\mbox{if}~  x_l \in [L_2^{D}(C_{1_i}) \cup L_3^{D} (C_{1_i})] \setminus U_1\vspace*{0.2cm}\\
	&x_l^{w(x_l)}  ~\mbox{if}~  x_l \in   U.       
  \end{cases}
	\end{equation*}

	Thus we can express  $f$ as
	\begin{equation}\label{f}
		f = \displaystyle{(\prod_{x_j} (x_j^{a_j})^{b_{j}} | x_j \in V \setminus U)(\prod_{x_m} (x_m^{w(x_m)})^{c_{m}} | x_m \in  U)}
	\end{equation}	  
	for some  $a_{j} = {\min{\{k,w(x_j)\}}} $ or $\max{\{k,w(x_j)\}},$ $b_{j} = 0 $ or $1$ and $c_m = 0 $ or $1.$ We want to find some $g \in \tilde{I}_{C_{1_1}}  \cap \tilde{I}_{C_{1_2}} \cap   \cdots \cap  \tilde{I}_{C_{1_{t_1}}} $ such that $\Phi(g) = f.$ We set $g_i=f_i$ if 
	$f_i$ involves variable from $V\setminus  U$ and $g_i=x_l^k$ if  
	$f_i = x_l^{w(x_l)}$ where  $x_l \in   U$ for $1 \leq i \leq t_1.$ 
	Therefore
	\begin{equation*}  
	g_i= 
	\begin{cases}
		&x_l^{\min{\{k,w(x_l)\}}} 
		\vspace*{0.2cm}~\mbox{if}~  x_l \in  L_1^{D^{\prime}}(C_{1_i})  \setminus U_2 \\
		&x_l^{k} 
		\vspace*{0.2cm}~\mbox{if}~  x_l \in  U_2 \\
		&x_l^{\max{\{k,w(x_l)\}}}   ~\mbox{if}~  x_l \in [L_2^{D^{\prime}}(C_{1_i}) \cup L_3^{D^{\prime}} (C_{1_i})] \setminus U_1\vspace*{0.2cm}\\
		&x_l^{k}  ~\mbox{if}~  x_l \in  U_1       
	\end{cases}
\end{equation*}

\begin{equation*}  
	~~~~~= 
	\begin{cases}
		&x_l^{\min{\{k,w(x_l)\}}} 
		\vspace*{0.2cm}~\mbox{if}~  x_l \in  L_1^{D^{\prime}}(C_{1_i})  \setminus U_2 \\
		&x_l^{\max{\{k,w(x_l)\}}}   ~\mbox{if}~  x_l \in [L_2^{D^{\prime}}(C_{1_i}) \cup L_3^{D^{\prime}} (C_{1_i})] \setminus U_1\vspace*{0.2cm}\\
		&x_l^{k}  ~\mbox{if}~  x_l \in   U.       
	\end{cases}
\end{equation*} 
	
	Here each $g_i \in \mathcal{G}({\tilde{I}}_{C_{1_i}}  )$ and	$\displaystyle{ \lcm (g_1,g_2,\ldots,g_{t_1}) = (\prod_{x_j} (x_j^{a_j})^{b_{j}} | x_j \in V \setminus U)(\prod_{x_m} (x_m)^{c_{m}} }| x_m \in  U).$  Let $g=\lcm (g_1,g_2,\ldots,g_{t_1}).$ Notice that $\Phi(g) = f.$   Thus $f = \Phi(g)= \Phi(\lcm (g_1,g_2,\ldots,g_{t_1}))$\\ $ \in \Phi(\tilde{I}_{C_{1_1}}  \cap \tilde{I}_{C_{1_2}} \cap   \cdots \cap  \tilde{I}_{C_{1_{t_1}}}    ) .$ Hence $       \Phi(\tilde{I}_{C_{1_1}}  \cap \tilde{I}_{C_{1_2}} \cap   \cdots \cap  \tilde{I}_{C_{1_{t_1}}}    ) =   {I}_{C_{1_1}}  \cap {I}_{C_{1_2}} \cap   \cdots \cap  {I}_{C_{1_{t_1}}}    $.
	By the similar argument, for $2 \leq i \leq r,$  we can prove that
	$$       \Phi(\tilde{I}_{C_{i_1}}  \cap \tilde{I}_{C_{i_2}} \cap   \cdots \cap  \tilde{I}_{C_{i_{t_i}}}    ) = {I}_{C_{i_1}}  \cap {I}_{C_{i_2}} \cap   \cdots \cap  {I}_{C_{i_{t_i}}}.          $$

	Let $h \in \mathcal{G}( ({I}_{C_{1_1}}  \cap {I}_{C_{1_2}} \cap   \cdots \cap  {I}_{C_{1_{t_1}}})^s       ).$ Then $h = h_1\cdots h_s$ for some $h_i$'s  $ \in   \mathcal{G}({I}_{C_{1_1}}  \cap {I}_{C_{1_2}} \cap   \cdots \cap  {I}_{C_{1_{t_1}}}).$
	By (\ref{f}),	for $1 \leq i \leq s,$ $\displaystyle{h_i = (\prod_{x_j} (x_j^{a_{j_i}})^{b_{j_i}} | x_j \in V \setminus U)(\prod_{x_m} (x_m^{w(x_m)})^{c_{m_i}} | x_m \in  U)}$
	for some  $a_{j_i} = {\min{\{k,w(x_l)\}}} $ or $\max{\{k,w(x_l)\}},$  $b_{j_i} = 0 $ or $1$ and  $c_{m_i} = 0 $ or $1.$     
	Hence $\displaystyle{h = (\prod_{x_j} x_j^{d_{j_1}} | x_j \in V \setminus U)}$
	$\displaystyle{(\prod_{x_m} (x_m^{w(x_m)})^{e_{k_1}} | x_m \in  U)}$ where $d_{j_1} = {a_{j_1}}{b_{j_1}} + \cdots + {a_{j_s}}{b_{j_s}} $ and $e_{m_1} = {c_{m_1}} + \cdots + {c_{m_s}}.$  
\end{proof}

In the following theorem, we show that the symbolic powers of edge ideals of $D$ and $D^{\prime}$ behave in a similar way.


\begin{theorem}\label{sym.theorem.1}
	Let   ${I}$ and $\tilde{I}$ be the edge ideals of   $D$ and $D^{\prime},$  respectively. Then $ \Phi(\tilde{I}^s)  = {I}^s   $ and $  \Phi(\tilde{I}^{(s)})  = {I}^{(s)}$ for all $ s \geq 1.$
	
\end{theorem}        
\begin{proof}

	By the definitions of ${I}$ and $\tilde{I}$, $ \Phi(\tilde{I})  =  {I}   $. Thus by Lemma \ref{atiyah}, we have $ \Phi(\tilde{I}^s)  = (\Phi(\tilde{I}) )^s =  {I}^s   $ for all $s \geq 1.$ Now we  claim that $  \Phi(\tilde{I}^{(s)})  = {I}^{(s)}.$ Let $C_{1_1},\ldots,C_{{r}_1}$ are the maximal strong vertex covers of both $ D $ and $ D^{\prime} $.       
	Let $C_{i_2},\ldots,C_{i_{t_i}}$ are the strong vertex covers of both $ D $ and $ D^{\prime} $ such that $C_{i_j}  \subset C_{i_1} $ for $2 \leq j \leq t_i$  and $1 \leq i \leq r.$ Then
	
	$\Phi(\tilde{I}^{(s)}) =      \Phi((\tilde{I}_{C_{1_1}}  \cap \tilde{I}_{C_{1_2}} \cap   \cdots \cap  \tilde{I}_{C_{1_{t_1}}}    )^s \cap \cdots \cap (\tilde{I}_{C_{r_1}}  \cap \tilde{I}_{C_{r_2}} \cap   \cdots \cap  \tilde{I}_{C_{r_{t_r}}}    )^s)\hspace*{0.5cm}$ (by Lemma \ref{cooper})\\ $\hspace*{1.35cm}\subseteq   \Phi((\tilde{I}_{C_{1_1}}  \cap \tilde{I}_{C_{1_2}} \cap   \cdots \cap  \tilde{I}_{C_{1_{t_1}}}    )^s) \cap \cdots \cap \Phi((\tilde{I}_{C_{r_1}}  \cap \tilde{I}_{C_{r_2}} \cap   \cdots \cap  \tilde{I}_{C_{r_{t_r}}}    )^s)\\\hspace*{11.9cm}$ (by Lemma \ref{atiyah})\\
	$\hspace*{1.35cm}=   ({I}_{C_{1_1}}  \cap {I}_{C_{1_2}} \cap   \cdots \cap  {I}_{C_{1_{t_1}}} )^s  \cap \cdots \cap  ({I}_{C_{r_1}}  \cap {I}_{C_{r_2}} \cap   \cdots \cap  {I}_{C_{r_{t_r}}} )^s$\\\hspace*{9.3cm} (by Lemma \ref{atiyah} and Lemma \ref{intersections})\\
	$\hspace*{1.35cm}=  {I}^{(s)} $	\hspace*{6.85cm} (by Lemma \ref{cooper}).        
	
	Hence $  \Phi(\tilde{I}^{(s)})  \subseteq {I}^{(s)}$ for all $ s \geq 1. $ 	It remains to show that $  {I}^{(s)}  \subseteq \Phi(\tilde{I}^{(s)})$ for all $ s \geq 1. $

	Let $ q \in \mathcal{G}({I}^{(s)}) = \mathcal{G}(({I}_{C_{1_1}}  \cap {I}_{C_{1_2}} \cap   \cdots \cap  {I}_{C_{1_{t_1}}} )^s  \cap \cdots \cap  ({I}_{C_{r_1}}  \cap {I}_{C_{r_2}} \cap   \cdots \cap  {I}_{C_{r_{t_r}}} )^s ) $.
	Then $q = \lcm(q_1,q_2,\ldots,q_r)$ for some $q_i \in \mathcal{G}( ({I}_{C_{i_1}}  \cap {I}_{C_{i_2}} \cap   \cdots \cap  {I}_{C_{i_{t_i}}})^s)$ where $1 \leq i \leq r.$ By Lemma \ref{intersections}, for $1 \leq i \leq r,$ we have\\
	$\hspace*{1cm}q_i = \displaystyle{(\prod_{x_j} x_j^{d_{j_i}} | x_j \in V \setminus U)(\prod_{x_m} (x_m^{w(x_m)})^{e_{m_i}} | x_m \in  U)}$ for some    $d_{j_i},e_{m_i} \geq  0 .$

	Hence $\displaystyle{ q = \lcm(q_1,q_2,\ldots,q_r) =    (\prod_{x_j}    x_j^{u_{j}} | x_j \in V \setminus U)(\prod_{x_m} (x_m^{w(x_m)})^{v_{m}} | x_m \in  U) }$ where each $u_j = \max \{d_{j_1},\ldots,d_{j_r}\}$ and  $v_k = \max \{e_{m_1},\ldots,e_{m_r}\}$.
	Let $p_i = \displaystyle{(\prod_{x_j} x_j^{d_{j_i}} | x_j \in V \setminus U)(\prod_{x_m} (x_m)^{e_{m_i}} | x_m \in  U)}$ for $1 \leq i \leq r.$  
	Then $  \lcm(p_1,p_2,\ldots,p_r) = \displaystyle{   (\prod_{x_j} x_j^{u_{j}} | x_j \in V \setminus U)(\prod_{x_m} (x_m)^{v_{m}} | x_m \in  U) }$   because each $u_j = \max \{d_{j_1},\ldots,d_{j_r}\}$ and  $v_m = \max \{e_{m_1},\ldots,e_{m_r}\}$. 
	Since $\Phi(p_i) = q_i\in  ({I}_{C_{i_1}}  \cap {I}_{C_{i_2}} \cap   \cdots \cap  {I}_{C_{i_{t_i}}})^s=\Phi((\tilde{I}_{C_{i_1}}  \cap \tilde{I}_{C_{i_2}} \cap   \cdots \cap  \tilde{I}_{C_{i_{t_i}}}    )^s)  $ and $ \Phi $ is an injective, $p_i \in (\tilde{I}_{C_{i_1}}  \cap \tilde{I}_{C_{i_2}} \cap   \cdots \cap  \tilde{I}_{C_{i_{t_i}}}    )^s$ for $1 \leq i \leq r.$ Let $p = \lcm(p_1,p_2,\ldots,p_r).$  Then $ \Phi(p) = q $ where $p =   \lcm(p_1,p_2,\ldots,p_r) \in (\tilde{I}_{C_{1_1}}  \cap \tilde{I}_{C_{1_2}} \cap   \cdots \cap  \tilde{I}_{C_{1_{t_1}}}    )^s \cap \cdots \cap (\tilde{I}_{C_{r_1}}  \cap \tilde{I}_{C_{r_2}} \cap   \cdots \cap  \tilde{I}_{C_{r_{t_r}}}    )^s =\   \tilde{I}^{(s)}$.
	Thus $q \in  \Phi(\tilde{I}^{(s)}) $.
	Hence $   {I}^{(s)} = \Phi(\tilde{I}^{(s)})  $ for all $ s \geq 1.$                	
\end{proof}

In the next result, we prove that the symbolic defects of edge ideals of $D$ and $D^{\prime}$ are same. 
\begin{proposition}\label{sdefect}
	Let $D$, $D^{\prime}$ and $\Phi$   are same as defined in Notation \ref{phi.}. Let   ${I}$ and $\tilde{I}$ be the edge ideals of   $D$ and $D^{\prime},$  respectively. Then  for each $s \geq 1,$ $$\sdefect(\tilde{I},s) = \sdefect(I,s).$$     
\end{proposition}

\begin{proof}
	Fix any $s \geq 1.$ Let $X = \mathcal{G}({I}^{(s)}) \setminus {I}^s$ and $X^{\prime} = \mathcal{G}(\tilde{I}^{(s)}) \setminus \tilde{I}^s$.
	First we claim that $\Phi(  X^{\prime} ) \subseteq X.$
	
	Suppose $ p $ 
	$\in  \mathcal{G}(\tilde{I}^{(s)}) \setminus \tilde{I}^s $.
	By the similar argument  used to get the general form of any element of $ \mathcal{G}({I}^{(s)})  $ in Theorem \ref{sym.theorem.1}, we can write
	$\displaystyle{ p =    (\prod_{x_j}    x_j^{u_{j}} | x_j \in V \setminus U)(\prod_{x_m} (x_m)^{v_{m}} | x_m \in  U) }$
	for   some $ u_j , v_k \geq    0. $ By Theorem \ref{sym.theorem.1}, $\displaystyle{ \Phi(p) =    (\prod_{x_j}    x_j^{u_{j}} | x_j \in V \setminus U)(\prod_{x_m} (x_m^{w(x_m)})^{v_{m}} | x_m \in  U) } \in {I}^{(s)}$. Let $q = \Phi(p).$ Suppose $q \notin $  $ \mathcal{G}({I}^{(s)})  $. Then $q$ must be multiple of some element of $ \mathcal{G}({{I}}^{(s)})$ (say $q^{\prime}$). By Theorem \ref{sym.theorem.1}, we can write $ q^{\prime}=$$\displaystyle{      (\prod_{x_j}    x_j^{{u_{j}}^{\prime}} | x_j \in V \setminus U)(\prod_{x_m} (x_m^{w(x_m)})^{{v_{m}}^{\prime}} | x_m \in  U) }$  where  each $   {{u_{j}}^{\prime}} \leq u_j ,    {{v_{m}}^{\prime}} \leq  v_m $ and at least one $   {{u_{j}}^{\prime}} < u_j $ or $   {{v_{m}}^{\prime}} <  v_m $.
	Let $\displaystyle{ p^{\prime} =     (\prod_{x_j}    x_j^{{u_{j}}^{\prime}} | x_j \in V \setminus U)}\\{(\prod_{x_m} (x_m)^{{v_{m}}^{\prime}} | x_m \in  U) }$. By Theorem \ref{sym.theorem.1}, we have ${I}^{(s)} = \Phi(\tilde{I}^{(s)})$. Since $ \Phi(p^{\prime}) = q^{\prime} \in {I}^{(s)} = \Phi(\tilde{I}^{(s)})$ and $ \Phi $ is an injective, $p^{\prime} \in   \tilde{I}^{(s)}$. Thus $ p $ 
	is  multiple of $p^{\prime}\in  \tilde{I}^{(s)},$ which is a contradiction  because $p \in  \mathcal{G}(\tilde{I}^{(s)})  $. Therefore $q \in \mathcal{G}({I}^{(s)})$. Since $ p $ 
	$\notin   \tilde{I}^s ,$ it is easy to see that $ q $ 
	$\notin   {I}^s$. So $ q $ 
	$\in  \mathcal{G}({I}^{(s)}) \setminus   {I}^s $ and hence $\Phi(  X^{\prime} ) \subseteq X.$

	Now consider the map $	\Phi|_{X^{\prime}} : X^{\prime} \longrightarrow X. $ It is enough to show $\Phi|_{X^{\prime}}$ is bijective.
	We know $\Phi|_{X^{\prime}}$ is injective.  
	Suppose $ g \in  \mathcal{G}({I}^{(s)}) \setminus {I}^s $. Then by   Theorem \ref{sym.theorem.1}, there exists $ f \in  \mathcal{G}(\tilde{I}^{(s)}) \setminus \tilde{I}^s $ such that $ \Phi|_{X^{\prime}}(f) = g.$ So $\Phi|_{X^{\prime}}$ is surjective and hence $\Phi|_{X^{\prime}}$  is bijective.  
\end{proof}

\begin{corollary}\label{cor}
	Let $D$,  $D^{\prime}$ and $\Phi$   are same as defined in Notation \ref{phi.}. Let   ${I}$ and $\tilde{I}$ be the edge ideals of   $D$ and $D^{\prime},$  respectively. Then      $ {\tilde{I}}^{(s)} = {\tilde{I}}^s $  if and only if $ {I}^{(s)} = {I}^s $   for each $s \geq 1.$    
\end{corollary}

\begin{proof}  
	By Proposition \ref{sdefect}, $\sdefect(\tilde{I},s) =0$ if and only if $ \sdefect(I,s)=0$ for each $s \geq 1.$ Hence the proof follows.  
\end{proof}

If all the vertices of   $~V^{*}(D)$ are sinks, we get the following two results. 

\begin{corollary}\label{cor2}  
	Let $D$ be a  $k-$edge weighted VEW graph $ D $ where the vertices of   $~V^{*}(D)$ are sinks and its  underlying graph is $G$.  Then      $ {{I(G)}}^{(s)} = {{I(G)}}^s $  if and only if $ {I(D)}^{(s)} = {I(D)}^s $   for each $s \geq 1.$    	
\end{corollary}

\begin{proof}
	Let $D^{\prime}$  is same as defined in Notation \ref{phi.}. Then $D^{\prime} $ is a  $k-$vertex weighted  $k-$edge weighted VEW graph. By Corollary \ref{cor},   $ {{I(D^{\prime})}}^{(s)} = {{I(D^{\prime})}}^s $  if and only if $ {I(D)}^{(s)} = {I(D)}^s $   for each $s \geq 1.$ By Corollary \ref{kgraph2},  $ {I(G)}^{(s)} = {I(G)}^s $   if and only if  $ {{I(D^{\prime})}}^{(s)} = {{I(D^{\prime})}}^s $  for each $s \geq 1.$   Hence the proof follows.         
\end{proof}

\begin{corollary}\label{cor3} 
	Let $D$ be  a $k-$edge weighted VEW graph  where the vertices of   $~V^{*}(D)$ are sinks and its underlying graph is $G$. Then   $G$ is bipartite if and only if $ {{I(D)}^{(s)}} = {{I(D)}^{s}} $ for all $ s \geq 2 $.    	
\end{corollary}  

\begin{proof}
	
	By \cite[Theorem 5.9]{simis}, $G$ is bipartite if and only if $ {{I(G)}^{(s)}} = {{I(G)}^{s}} $ for all $ s \geq 2 $. Then the proof follows from  Corollary \ref{cor2}.  		       
\end{proof}

%
%
%
%
%
%
%
%
%
%
%

\begin{corollary}\label{cor5} 
	Let $D$ be  a  $k-$vertex weighted  $k-$edge weighted VEW even cycle of length $4$. Then    $ {{I(D)}^{(s)}} = {{I(D)}^{s}} $ for all $ s \geq 2 $.    	
\end{corollary}  

\begin{proof}
Since the underlying graph is bipartite,	
the proof follows from  Corollary \ref{cor3}.  		       
\end{proof}

\begin{definition}
	A star graph $ S_n $ of order $ n $ is a tree on $n+1$ vertices with one vertex having  degree $n$ and the other $ n $ vertices having  degree $1.$     
\end{definition}

\begin{corollary}\label{cor6} 
	Let $D$ be  a  $k-$vertex weighted  $k-$edge weighted VEW star graph of order $n$. Then    $ {{I(D)}^{(s)}} = {{I(D)}^{s}} $ for all $ s \geq 2 $.    	
\end{corollary}  

\begin{proof}
	Since the  star graph is bipartite,	
	the proof follows from  Corollary \ref{cor3}.  		       
\end{proof}  

\begin{remark}
	As an application of Theorem \ref{sym.theorem.1} and Corollary \ref{cor}, by studying
	the symbolic powers of edge ideals of one class of $ k-$edge weighted VEW graphs, we can get
	information about the symbolic powers of edge ideals of another class of $ k-$edge weighted VEW
	graphs. When we try to find the necessary and sufficient condition for the equality of
	ordinary and symbolic powers of edge ideals of a certain class of $ k-$edge weighted VEW
	graphs, as an application of Corollary \ref{cor}, we can omit the checking of equality of
	ordinary and symbolic powers of the edge ideals of those $ k-$edge weighted VEW graphs where
	some vertex with  weight $ \neq k $ is sink. Hence we need to check the equality only
	for a smaller class of graphs.
\end{remark}

In the next result, as an application of Corollary \ref{cor}, we give necessary and sufficient
condition for the equality of  ordinary and symbolic powers of edge ideals of
$ k-$edge weighted VEW even cycles of length $ 4 $, which are not naturally oriented.

\begin{proposition}\label{evencycle4}
	Let    $D$ be  a $k-$edge weighted VEW even cycle which
	is not naturally oriented, with  underlying graph is   $C_{4} = (x_1,x_2,x_3,x_{4})$  and at least one vertex of $D$ has  weight $\neq k$. Then $ I(D)^{(s)} = I(D)^s $ for all $s \geq 2$   if and only if $D$ is not of
	class $ (6) $ (see Figure \ref{fig.2}).
\end{proposition}

\begin{proof}
	
	Let $D^{\prime} $ is same as defined  in
	Notation \ref{phi.}.  Let $I= I(D)$ and $\tilde{I}= I(D^{\prime})$.	Since $D$ is a $k-$edge weighted VEW even cycle of length $4$, which is not naturally oriented, $D$ has one or two sink vertices.  
	We check the equality of ordinary and symbolic powers by
	considering different cases depending upon the number of sink vertices. We do not consider any weighted oriented even cycle which can be regarded as some weighted naturally oriented even cycle by changing the orientation of edges.  If $D$ has one sink vertex, then $D$ is one of the  classes $(1)$, $(2)$, $(3)$, $(4)$ and $(5)$. If $D$ has two sink vertices, then $D$ is of class $(6)$.

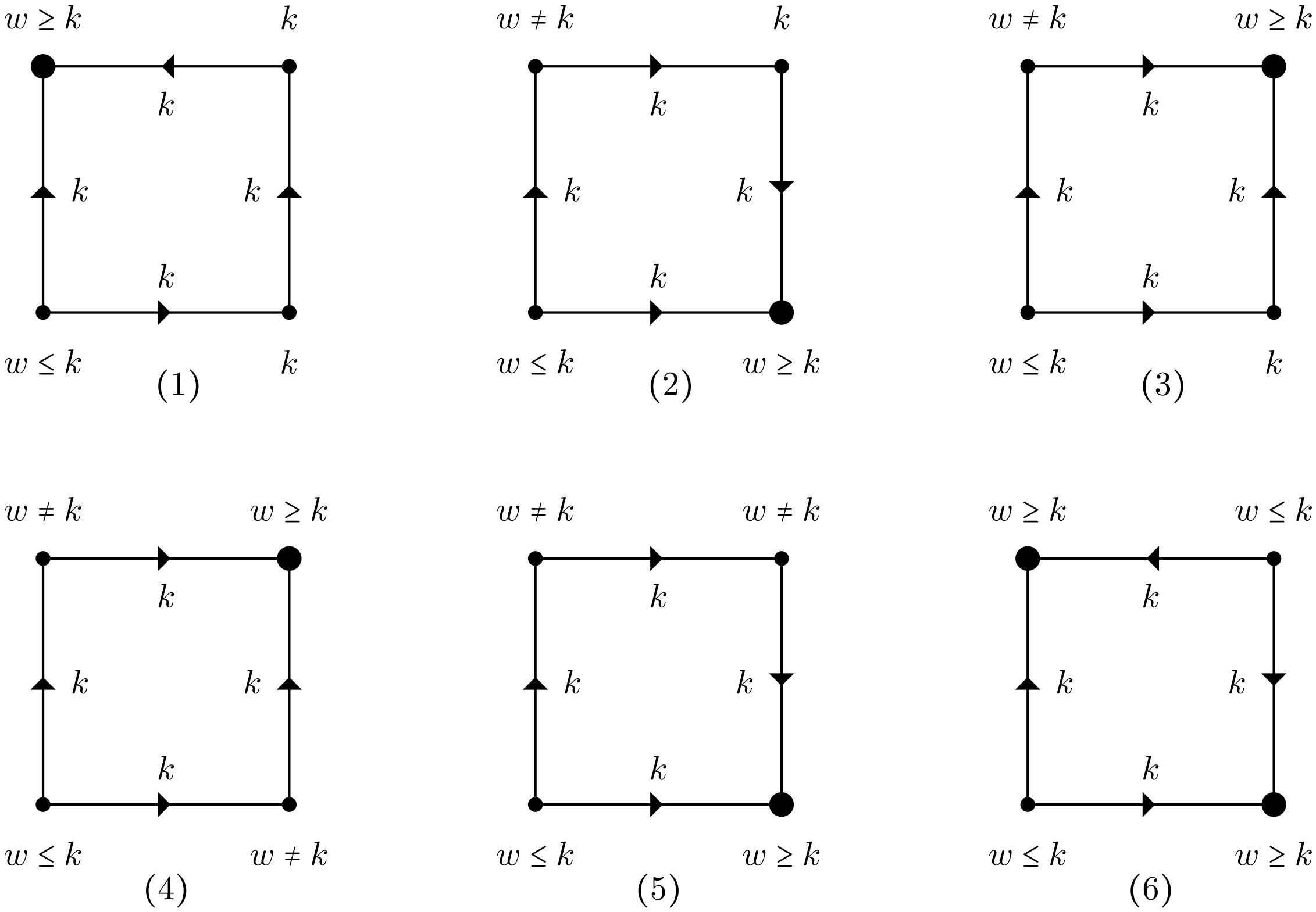
\begin{figure}[!ht]
	\begin{tikzpicture}[scale=1.4]
		\begin{scope}[ thick, every node/.style={sloped,allow upside down}] 
			\definecolor{ultramarine}{rgb}{0.07, 0.04, 0.56} 
			\definecolor{zaffre}{rgb}{0.0, 0.08, 0.66}

%
%
%
%
%
%
%
%
%
%
%

	\draw[fill, black] (0,0) --node {\midarrow}(0,2);
	\draw[fill, black] (2,0) --node {\midarrow}(2,2);
			\draw[fill, black] (2,2) --node {\midarrow}(0,2);
			\draw[fill, black] (0,0) --node {\midarrow}(2,0);
			\draw [fill] [fill] (0,0) circle [radius=0.05];
			\draw[fill] [fill] (2,0) circle [radius=0.05];
			\draw[fill] [fill] (2,2) circle [radius=0.05];
			\draw[fill] [fill] (0,2) circle [radius=0.09];

			\node at (0,-0.4) {$w \leq k$};
			\node at (2,-0.4) {$k$};
			\node at (2,2.4) {$k$};
			\node at (0,2.4) {$w \geq k$};
			
\node at (1,0.3) {$k$};
\node at (1,1.7){$k$};
\node at (0.3,1){$k$};
\node at (1.7,1){$k$};

  \node at (1.1,-0.6) {$(1)$};

			\draw[fill, black] (4,0) --node {\midarrow}(4,2);
			\draw[fill, black] (4,2) --node {\midarrow}(6,2);
			\draw[fill, black] (6,2) --node {\midarrow}(6,0);
			\draw[fill, black] (4,0) --node {\midarrow}(6,0);
			\draw [fill] [fill] (4,0) circle [radius=0.05];
			\draw[fill] [fill] (6,0) circle [radius=0.09];
			\draw[fill] [fill] (6,2) circle [radius=0.05];
			\draw[fill] [fill] (4,2) circle [radius=0.05];

			\node at (4,-0.4) {$w \leq k$};
			\node at (6,-0.4) {$w \geq k$};
			\node at (6,2.4) {$k$};
			\node at (4,2.4) {$w \neq k$};

			\node at (5,0.3) {$k$};
			\node at (5,1.7){$k$};
			\node at (4.3,1){$k$};
			\node at (5.7,1){$k$};

			\node at (5.1,-0.6) {$(2)$};

			\draw[fill, black] (8,0) --node {\midarrow}(8,2);
			\draw[fill, black] (8,2) --node {\midarrow}(10,2);
			\draw[fill, black] (10,0) --node {\midarrow}(10,2);
			\draw[fill, black] (8,0) --node {\midarrow}(10,0);
			\draw [fill] [fill] (8,0) circle [radius=0.05];
			\draw[fill] [fill] (10,0) circle [radius=0.05];
			\draw[fill] [fill] (10,2) circle [radius=0.09];
			\draw[fill] [fill] (8,2) circle [radius=0.05];

			\node at (8,-0.4) {$w \leq k$};
			\node at (10,-0.4) {$k$};
			\node at (10,2.4) {$w \geq k$};
			\node at (8,2.4) {$w \neq k$};

			\node at (9,0.3) {$k$};
			\node at (9,1.7){$k$};
			\node at (8.3,1){$k$};
			\node at (9.7,1){$k$};

			\node at (9.1,-0.6) {$(3)$};

%
%
%
%
%
%
%
%
%

			\draw[fill, black] (0,-4) --node {\midarrow}(0,-2);
			\draw[fill, black] (2,-4) --node {\midarrow}(2,-2);
			\draw[fill, black] (0,-2) --node {\midarrow}(2,-2);
			\draw[fill, black] (0,-4) --node {\midarrow}(2,-4);
			\draw [fill] [fill] (0,-4) circle [radius=0.05];
			\draw[fill] [fill] (2,-4) circle [radius=0.05];
			\draw[fill] [fill] (2,-2) circle [radius=0.09];
			\draw[fill] [fill] (0,-2) circle [radius=0.05];

			\node at (0,-4.4) {$w \leq k$};
			\node at (2,-4.4) {$w \neq k$};
			\node at (2,-1.6) {$w \geq k$};
			\node at (0,-1.6) {$w \neq k$};
			
			\node at (1,-3.7) {$k$};
			\node at (1,-2.3){$k$};
			\node at (0.3,-3){$k$};
			\node at (1.7,-3){$k$};

			\node at (1,-4.7) {$(4)$};

			\draw[fill, black] (4,-4) --node {\midarrow}(4,-2);
			\draw[fill, black] (6,-2) --node {\midarrow}(6,-4);
			\draw[fill, black] (4,-2) --node {\midarrow}(6,-2);
			\draw[fill, black] (4,-4) --node {\midarrow}(6,-4);
			\draw [fill] [fill] (4,-4) circle [radius=0.05];
			\draw[fill] [fill] (6,-4) circle [radius=0.09];
			\draw[fill] [fill] (6,-2) circle [radius=0.05];
			\draw[fill] [fill] (4,-2) circle [radius=0.05];

			\node at (4,-4.4) {$w \leq k$};
			\node at (6,-4.4) {$w \geq k$};
			\node at (6,-1.6) {$w \neq k$};
			\node at (4,-1.6) {$w \neq k$};

			\node at (5,-3.7) {$k$};
			\node at (5,-2.3){$k$};
			\node at (4.3,-3){$k$};
			\node at (5.7,-3){$k$};

			\node at (5,-4.7) {$(5)$};

			\draw[fill, black] (8,-4) --node {\midarrow}(8,-2);
			\draw[fill, black] (10,-2) --node {\midarrow}(10,-4);
			\draw[fill, black] (10,-2) --node {\midarrow}(8,-2);
			\draw[fill, black] (8,-4) --node {\midarrow}(10,-4);
			\draw [fill] [fill] (8,-4) circle [radius=0.05];
			\draw[fill] [fill] (10,-4) circle [radius=0.09];
			\draw[fill] [fill] (10,-2) circle [radius=0.05];
			\draw[fill] [fill] (8,-2) circle [radius=0.09];

			\node at (8,-4.4) {$w \leq k$};
			\node at (10,-4.4) {$w \geq k$};
			\node at (10,-1.6) {$w \leq k$};
			\node at (8,-1.6) {$w \geq k$};

			\node at (9,-3.7) {$k$};
			\node at (9,-2.3){$k$};
			\node at (8.3,-3){$k$};
			\node at (9.7,-3){$k$};

			\node at (9,-4.7) {$(6)$};

		\end{scope}
	\end{tikzpicture}
	\caption{All classes of $k-$edge weighted VEW even cycles of length $ 4 $, which are not naturally oriented.}\label{fig.2}
\end{figure}

Assume that $D$ is one of the  classes (1) and (6).

Then $D^{\prime}$ is  a  $k-$vertex weighted  $k-$edge weighted VEW even cycle of length $4$. Then by Corollary \ref{cor5},    $ {{\tilde{I} }^{(s)} } = {\tilde{I}}^{s} $ for all $ s \geq 2 $.  Then by Corollary \ref{cor}, $ \tilde{I}^{(s)} = \tilde{I}^{s} $ for all $ s \geq 2 $  implies $ I^{(s)} = I^s $ for all $s \geq 2$.

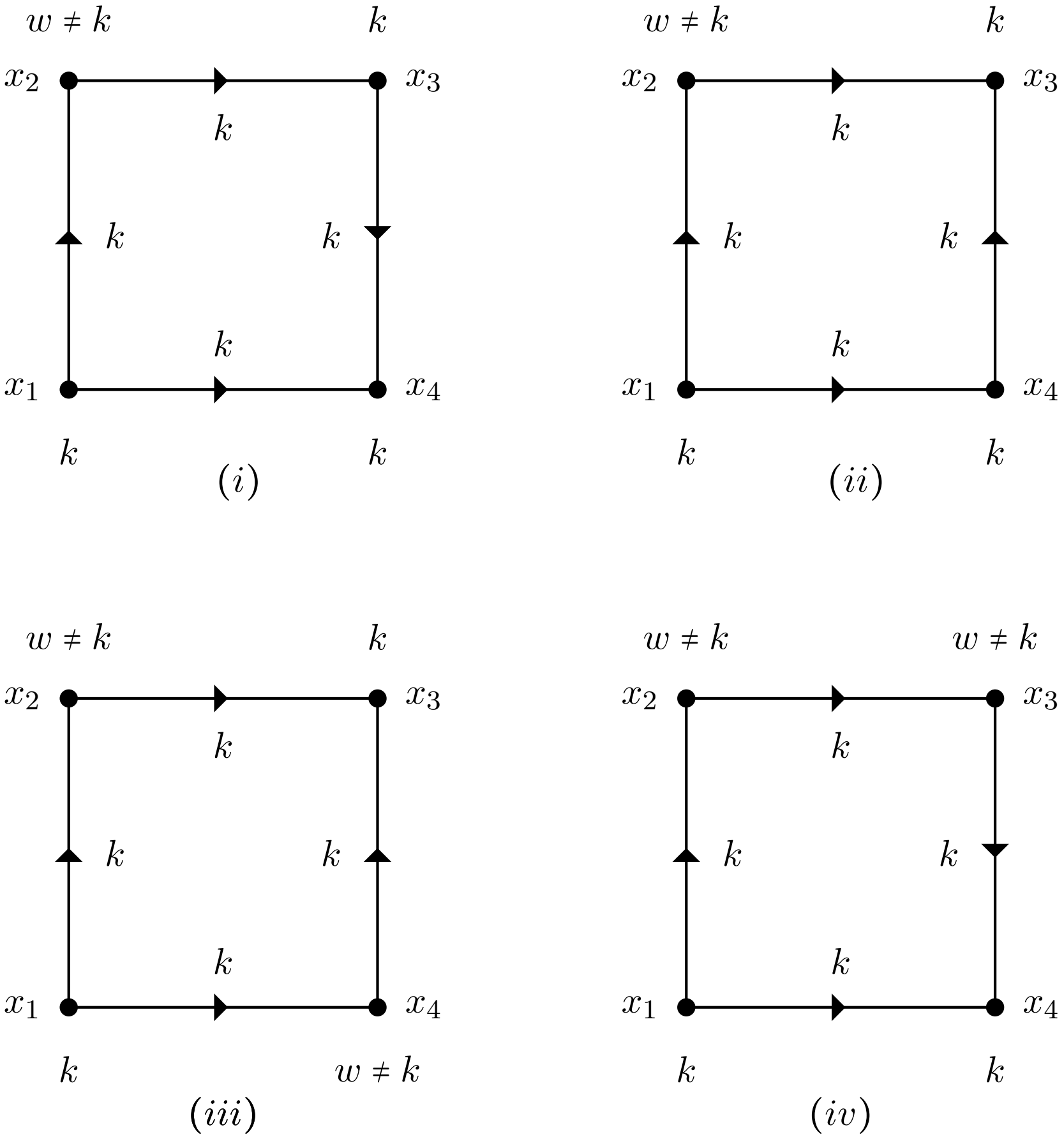
\begin{figure}[!ht]
	\begin{tikzpicture}[scale=1.6]
		\begin{scope}[ thick, every node/.style={sloped,allow upside down}] 
			\definecolor{ultramarine}{rgb}{0.07, 0.04, 0.56} 
			\definecolor{zaffre}{rgb}{0.0, 0.08, 0.66}

\draw[fill, black] (4,0) --node {\midarrow}(4,2);
\draw[fill, black] (4,2) --node {\midarrow}(6,2);
\draw[fill, black] (6,2) --node {\midarrow}(6,0);
\draw[fill, black] (4,0) --node {\midarrow}(6,0);
\draw [fill] [fill] (4,0) circle [radius=0.05];
\draw[fill] [fill] (6,0) circle [radius=0.05];
\draw[fill] [fill] (6,2) circle [radius=0.05];
\draw[fill] [fill] (4,2) circle [radius=0.05];

\node at (4,-0.4) {$k$};
\node at (6,-0.4) {$k$};
\node at (6,2.4) {$k$};
\node at (4,2.4) {$w \neq k$};

\node at (5,0.3) {$k$};
\node at (5,1.7){$k$};
\node at (4.3,1){$k$};
\node at (5.7,1){$k$};

\node at (3.7,0) {$x_1$};
\node at (6.3,0) {$x_4$};
\node at (6.3,2) {$x_3$};
\node at (3.7,2) {$x_2$};

\node at (5.1,-0.6) {$(i)$};

			\draw[fill, black] (8,0) --node {\midarrow}(8,2);
			\draw[fill, black] (8,2) --node {\midarrow}(10,2);
			\draw[fill, black] (10,0) --node {\midarrow}(10,2);
			\draw[fill, black] (8,0) --node {\midarrow}(10,0);
			\draw [fill] [fill] (8,0) circle [radius=0.05];
			\draw[fill] [fill] (10,0) circle [radius=0.05];
			\draw[fill] [fill] (10,2) circle [radius=0.05];
			\draw[fill] [fill] (8,2) circle [radius=0.05];

			\node at (8,-0.4) {$ k$};
			\node at (10,-0.4) {$ k$};
			\node at (10,2.4) {$k$};
			\node at (8,2.4) {$w \neq k$};

			\node at (9,0.3) {$k$};
			\node at (9,1.7){$k$};
			\node at (8.3,1){$k$};
			\node at (9.7,1){$k$};

			\node at (9.1,-0.6) {$(ii)$};

\node at (7.7,0) {$x_1$};
\node at (10.3,0) {$x_4$};
\node at (10.3,2) {$x_3$};
\node at (7.7,2) {$x_2$};

%
%
%
%
%
%
%
%
%
%
%
%
%

			\draw[fill, black] (4,-4) --node {\midarrow}(4,-2);
			\draw[fill, black] (6,-4) --node {\midarrow}(6,-2);
			\draw[fill, black] (4,-2) --node {\midarrow}(6,-2);
			\draw[fill, black] (4,-4) --node {\midarrow}(6,-4);
			\draw [fill] [fill] (4,-4) circle [radius=0.05];
			\draw[fill] [fill] (6,-4) circle [radius=0.05];
			\draw[fill] [fill] (6,-2) circle [radius=0.05];
			\draw[fill] [fill] (4,-2) circle [radius=0.05];

			\node at (4,-4.4) {$ k $};
			\node at (6,-4.4) {$w \neq k$};
			\node at (6,-1.6) {$ k $};
			\node at (4,-1.6) {$w \neq k$};
			
			\node at (5,-3.7) {$k$};
			\node at (5,-2.3){$k$};
			\node at (4.3,-3){$k$};
			\node at (5.7,-3){$k$};
			
			\node at (3.7,-4) {$x_1$};
			\node at (6.3,-4) {$x_4$};
			\node at (6.3,-2) {$x_3$};
			\node at (3.7,-2) {$x_2$};

			\node at (5,-4.7) {$(iii)$};

			\draw[fill, black] (8,-4) --node {\midarrow}(8,-2);
			\draw[fill, black] (10,-2) --node {\midarrow}(10,-4);
			\draw[fill, black] (8,-2) --node {\midarrow}(10,-2);
			\draw[fill, black] (8,-4) --node {\midarrow}(10,-4);
			\draw [fill] [fill] (8,-4) circle [radius=0.05];
			\draw[fill] [fill] (10,-4) circle [radius=0.05];
			\draw[fill] [fill] (10,-2) circle [radius=0.05];
			\draw[fill] [fill] (8,-2) circle [radius=0.05];

			\node at (8,-4.4) {$ k $};
			\node at (10,-4.4) {$ k $};
			\node at (10,-1.6) {$w \neq k$};
			\node at (8,-1.6) {$w \neq k$};

			\node at (9,-3.7) {$k$};
			\node at (9,-2.3){$k$};
			\node at (8.3,-3){$k$};
			\node at (9.7,-3){$k$};

			\node at (7.7,-4) {$x_1$};
			\node at (10.3,-4) {$x_4$};
			\node at (10.3,-2) {$x_3$};
			\node at (7.7,-2) {$x_2$};

			\node at (5,-4.7) {$(iii)$};

			\node at (9,-4.7) {$(iv)$};

		\end{scope}
	\end{tikzpicture}
	\caption{Some $k-$edge weighted VEW even cycles of length $ 4 $, which are not naturally oriented.}\label{fig.4}
\end{figure}
Assume that $D$ is of class $(2)$.

Then   $D^{\prime}$ is a $k-$edge weighted VEW even cycle of class $(i)$ (see Figure \ref{fig.4}). 	Then we can think $D^{\prime} $ as a $k-$edge weighted VEW naturally oriented even cycle, where one vertex of $D^{\prime} $ has weight $  \neq  k$.  Using
Proposition \ref{evencycle2}, we get $ \tilde{I}^{(s)} = \tilde{I}^{s} $ for all $ s \geq 2 $.  Then by Corollary \ref{cor},  $ I^{(s)} = I^s $ for all $s \geq 2$.

Assume that $D$ is of class $(3)$.

Then   $D^{\prime}$ is a $k-$edge weighted VEW even cycle of class $(ii)$ (see Figure \ref{fig.4}). 	Then we can think $D^{\prime} $ as a $k-$edge weighted VEW naturally oriented even cycle, where one vertex of $D^{\prime} $ has weight $  \neq  k$.  Using
Proposition \ref{evencycle2}, we get $ {\tilde{I}^{(s)}} = {\tilde{I}^{s}} $ for all $ s \geq 2 $.  Then by Corollary \ref{cor},  $ I^{(s)} = I^s $ for all $s \geq 2$.

Assume that $D$ is of class $(4)$. Then   $D^{\prime}$ is a $k-$edge weighted VEW even cycle of class $(iii)$ (see Figure \ref{fig.4}).
Then $ \tilde{I} = (x_1^kx_2^{\max\{k,w(x_{2})\}}, x_2^{\min\{k,w(x_{2})\}}x_3^k, x_4^{\min\{k,w(x_{4})\}}x_3^k, x_1^kx_4^{\max\{k,w(x_{4})\}}).$  By the similar argument as in Proposition \ref{evencycle2}, we find 
$ \tilde{I}^{(s)} = (x_1^k, x_3^k)^s \bigcap ((x_2^{\max\{k,w(x_{2})\}}
, x_3^k,\\ x_4^{\max\{k,w(x_{4})\}}) \cap
(x_2^{\min\{k,w(x_{2})\}}, x_4^{\min\{k,w(x_{4})\}}))^s = (x_1^k, x_3^k)^s \cap (x_2^{\max\{k,w(x_{2})\}}
, x_2^{\min\{k,w(x_{2})\}}x_3^k,\\ x_3^kx_4^{\min\{k,w(x_{2})\}}, x_4^{\max\{k,w(x_{4})\}})^s $. 
Let $ \bar{m} \in  \mathcal{G}(I^{(s)}). $ Then $ \bar{m} = \lcm(m_1,m_2) $ for some $ m_1  \in  \mathcal{G}((x_1^k, x_3^k)^s) $ and $ m_2  \in  \mathcal{G}((x_2^{\max\{k,w(x_{2})\}}
, x_2^{\min\{k,w(x_{2})\}}x_3^k, x_3^kx_4^{\min\{k,w(x_{4})\}}, x_4^{\max\{k,w(x_{4})\}})^s) $. Thus $ m_1 = (x_1^k)^{a_1}(x_3^k)^{a_2} $ and $ m_2 = (x_2^{\max\{k,w(x_{2})\}})^{b_1}(x_2^{\min\{k,w(x_{2})\}}x_3^k)^{b_2}(x_3^kx_4^{\min\{k,w(x_{4})\}})^{b_3}\\(x_4^{\max\{k,w(x_{4})\}})^{b_4} $ for some
$ a_i, b_i \geq 0 $ with $ a_1 + a_2 = s $ and $ b_1 + b_2 + b_3 + b_4 = s. $


Assume that $ a_1 \geq b_1 + b_4.$

Then $ (x_1^k)^{a_1}(x_2^{\max\{k,w(x_{2})\}})^{b_1}(x_2^{\min\{k,w(x_{2})\}}x_3^k)^{b_2}(x_3^kx_4^{\min\{k,w(x_{2})\}})^{b_3}(x_4^{\max\{k,w(x_{4})\}})^{b_4}
\divides \\\lcm(m_1,m_2) = \bar{m}.$ Since $ x_1^kx_2^{\max\{k,w(x_{2})\}}
$ and $ x_1^kx_4^{\max\{k,w(x_{4})\}} \in 
\mathcal{G}(I), $ $ x_1^{ka_1}(x_2^{\max\{k,w(x_{2})\}})^{b_1}\\(x_4^{\max\{k,w(x_{4})\}})^{b_4}$ can be expressed as a multiple of product of $ b_1 + b_4 $ elements of
$ \mathcal{G}(I). $ So $ \bar{m} \in I^{(b_2+b_3)+(b_1+b_4) }= I^s.$

Now assume that $ a_1 < b_1 + b_4.$ Then $ a_2 > b_2 + b_3.$

Thus $ \bar{m} = \lcm(m_1,m_2) = x_1^{ka_1}x_3^{a_2-(b_2+b_3)}(x_2^{\max\{k,w(x_{2})\}})^{b_1}(x_2^{\min\{k,w(x_{2})\}}x_3^k)^{b_2}(x_3^kx_4^{\min\{k,w(x_{4})\}})^{b_3}\\(x_4^{\max\{k,w(x_{4})\}})^{b_4} $.
Here $ a_1 + a_2 -
(b_2 + b_3) = s - (b_2 + b_3) = b_1 + b_4.$ Thus $x_1^{ka_1}x_3^{a_2-(b_2+b_3)}(x_2^{\max\{k,w(x_{2})\}})^{b_1}\\(x_4^{\max\{k,w(x_{4})\}})^{b_4}$ can be expressed as a multiple of product of $ b_1 + b_4 $ elements of
$ \mathcal{G}(I). $ So $ \bar{m} \in I^{(b_2+b_3)+(b_1+b_4) }= I^s.$

Hence $ I^{(s)} = I^s $ for all $s \geq 2$.

  Assume that $D$ is of class $(5)$.
  
  Then   $D^{\prime}$ is a $k-$edge weighted VEW even cycle of class $(iv)$ (see Figure \ref{fig.4}). 	Then we can think $D^{\prime} $ as a $k-$edge weighted VEW naturally oriented even cycle of length $4$, where only two consecutive vertices of $D^{\prime} $ have  weight $  \neq  k$. By 
  Proposition \ref{evencycle2}, we have $ \tilde{I}^{(s)} \neq \tilde{I}^s $  for some $s \geq 2$. Then by Corollary \ref{cor},  we get $ I^{(s)} \neq I^s $. Hence the proof follows.	
\end{proof}

Next we see another application of Corollary   to $k-$edge weighted VEW star graphs.

In the next theorem, we show that the  ordinary and
symbolic powers of edge ideal of any $k-$edge weighted VEW star graph are equal.
\begin{theorem}\label{stargraph}  
	Let $D$  be  a $k-$edge weighted VEW star graph whose underlying graph is $S_n$ for some $n \geq 2$. Then  $ I(D)^{(s)} = I(D)^s $ for all $s \geq 2.$          
\end{theorem}

\begin{proof}
	
	Let $V(D) =   \{x_0,x_1,\ldots,x_n     \}$ with $\deg_D(x_0) = n$ and $\deg_D(x_i)=1$ if $i \neq 0$. Here $E(S_n) =  \{ \{x_0,x_1   \},\{x_0,x_2   \},\ldots,\{x_0,x_n\} \}$.

\textbf{Case (1)}	Assume that $x_0$ is a source vertex. 
	
	Then each  $x_i$ for $i \neq 0$ is a sink vertex. Note that vertices of $V^*(D)$ are sinks and the underlying graph $S_n$ is bipartite. Thus by Corollary \ref{cor3}, we have  $ I(D)^{(s)} = I(D)^s $  for all $s \geq 2.$

   \textbf{Case (2)}	Assume that $x_0$ is a sink vertex. 
   
   Then each  $x_i$ for $i \neq 0$ is a source vertex. In this case, if there is some  vertex   of $V^*(D)$, that must be  sink. Thus by Corollary \ref{cor3}, we have  $ I(D)^{(s)} = I(D)^s $  for all $s \geq 2.$

\textbf{Case (3)}  Assume that $x_0$ is neither a source nor a sink vertex.

	$\textbf{\underline{\mbox{Case  (3.a)}}}$ Assume that $w(x_0) = k.$

	Then each  $x_i$ for $i \neq 0$ is a sink or source vertex. Observe that  vertices of $V^*(D)$ are sinks. Thus by Corollary \ref{cor3}, we have  $ I(D)^{(s)} = I(D)^s $  for all $s \geq 2.$

		$\textbf{\underline{\mbox{Case  (3.b)}}}$ Assume that $w(x_0) \neq k.$

Here  $ N_D^+(x_0) \neq \phi $  and  $ N_D^-(x_0) \neq \phi $.    
Without loss of generality we can assume that  $ N_D^+(x_0) = \{ x_1,x_2,\ldots,x_r \} $ and $ N_D^-(x_0) = \{ x_{r+1},x_{r+2},\ldots,x_n\}$ for some $r \geq 1$.  	 Observe that   $  x_0 \in V^*(D) $  is not sink, and   each  $x_i \in V(D) \setminus \{x_0\}$  is a sink or source vertex. Let $D^{\prime} $ is same as defined  in
	Notation \ref{phi.}. Then $w(x_i)=k$ for $1 \leq i \leq n$  in $D^{\prime}  $. Let $\tilde{I}= I(D^{\prime})$.
	By Corollary \ref{cor}, it is enough to show that $\tilde{I}^{(s)} = \tilde{I}^s $ for all $s \geq 2$.
	
	Note that the two minimal vertex covers of $D^{\prime}$ are $\{x_0\}$ and $\{x_1,\ldots,x_n     \}$. By Lemma \ref{MV}, these are strong vertex covers of $D^{\prime}.$ 
	
	Consider a vertex cover $C= \{x_0,x_1,x_2,\ldots,x_r\}$. Then $C^c =  \{ x_{r+1},x_{r+2},\ldots,x_n\}$. Here $ N_{D^{\prime}}^+(x_0) \cap C^c = \phi $ and $ N_{D^{\prime}}^-(x_0) \cap C^c \neq \phi  $. So $x_0 \in L_2^{D^{\prime}}(C)$.
	By Lemma \ref{L3}, $  L_3^{D^{\prime}}(C) = \{ x_1,x_2,\ldots,x_r \}.$ Since  $ x_0 \in  N_{D^{\prime}}^-(x_i) \cap V^*({D^{\prime}}) \cap L_2^{D^{\prime}}(C)$ for $1 \leq i \leq r,$ 
	$C$ is a strong vertex cover of ${D^{\prime}}$.
	
	Consider $C^{\prime} \subsetneq C$ as a  vertex cover of ${D^{\prime}}.$ Since $x_{r+1} \notin C^{\prime},$  $x_0 \in C^{\prime}$. Thus there exist $j$ and $k \in [r]$ such that $x_j\in C^{\prime}$ and $x_k \notin C^{\prime}.$ Without loss of generality $x_j = x_1$ and $x_k = x_2.$ By Lemma \ref{L3},   $x_{1} \in  L_3^{D^{\prime}}(C^{\prime})$. Here
	$N_{D^{\prime}}^-(x_1) = \{x_0\}  \subseteq L_1^{D^{\prime}}(C^{\prime})$ because $    N_{D^{\prime}}^+(x_0) \cap {C^{\prime}}^c  \neq \phi.$ Hence by Remark \ref{s.v.1}, $C^{\prime}$ is not strong. 
	
	Let $C_1= \{x_0\}$, $C_2 = \{x_1,\ldots,x_n     \}$ and $C_3 = \{x_0,x_1,\ldots,x_r     \}$.    
	Suppose  there exists a  strong vertex cover $C_4$ of ${D^{\prime}}$ other than $C_1,C_2$ and $C_3$. We know that any vertex cover which is a proper subset of $C_3$ can not be strong.
	Thus $C_4$ must contain $x_0$ and some vertex $x_i \in \{ x_{r+1},x_{r+2},\ldots,x_n\}$. Without loss of generality we can assume that $C_4$  contains $x_0$ and  $x_{r+1}$.  
	By Lemma \ref{L3},   $x_{r+1} \in  L_3^{D^{\prime}}(C_4) $. Since $N_{D^{\prime}}^-(x_{r+1}) = \phi  ,$ by Remark \ref{s.v.1}, $C_4$ is not a strong vertex cover of ${D^{\prime}}$. Hence $C_1,C_2$ and $C_3$ are the only  strong vertex covers of ${D^{\prime}}.$ Consider  $C_1= \{x_0\}.$ Here $   x_1 \in  N_{D^{\prime}}^+(x_0) \cap C_1^c    $. So  $ L_1^{D^{\prime}}(C_1) = \{x_0\}$. Hence $\tilde{I}_{C_1} =(x_0^{\min\{k,w(x_{0})\}}).$
	Consider  $C_2 = \{x_1,\ldots,x_n     \}.$
	Then   $\tilde{I}_{C_2} =( x_1^k,\ldots, x_r^k, x_{r+1}^k,\ldots,x_n^k).$
	Consider   $C_3 = \{x_0,x_1,\ldots,x_r     \}.$ We know $  L_2^{D^{\prime}}(C_3) = \{ x_0 \} $. This implies $\tilde{I}_{C_3} =( x_0^{\max\{k,w(x_{0})\}}, x_1^k,\ldots, x_r^k ).$
	Hence by Lemma \ref{cooper}, we have
	\begin{align*}
		\tilde{I}^{(s)} &= ( ( x_0^{\max\{k,w(x_{0})\}}, x_1^k,\ldots, x_r^k  )\cap(x_0^{\min\{k,w(x_{0})\}})   )^s \bigcap ( x_1^k,\ldots, x_r^k, x_{r+1}^k,\ldots,x_n^k  )^s\\
		&= (  x_0^{\max\{k,w(x_{0})\}}, x_0^{\min\{k,w(x_{0})\}}x_1^k,\ldots, x_0^{\min\{k,w(x_{0})\}}x_r^k )^s \bigcap ( x_1^k,\ldots, x_r^k, x_{r+1}^k,\ldots,x_n^k  )^s. 
	\end{align*}
	Let $\bar{m} \in \mathcal{G}(\tilde{I}^{(s)} )$. Then $\bar{m} = \lcm(m_1,m_2)$ for some $m_1 \in \mathcal{G}((  x_0^{\max\{k,w(x_{0})\}}, x_0^{\min\{k,w(x_{0})\}}x_1^k,\\
	\ldots, x_0^{\min\{k,w(x_{0})\}}x_r^k )^s  )$ and $m_2 \in \mathcal{G}(( x_1^k,\ldots, x_r^k, x_{r+1}^k,\ldots,x_n^k  )^s ).$ Thus   $ m_1 =   (x_0^{\max\{k,w(x_{0})\}})^{a_0}\\
	 (x_0^{\min\{k,w(x_{0})\}}x_1^k)^{a_1}\cdots (x_0^{\min\{k,w(x_{0})\}}x_r^k)^{a_r}$   and  $ m_2 =  x_1^{kb_1} \cdots   x_r^{kb_r} x_{r+1}^{kb_{r+1}}  \cdots x_n^{kb_n}    $ for some $a_i, b_i \geq 0$ with   $\displaystyle{ \sum_{i=0}^{r}a_i  = s}$ and $\displaystyle{ \sum_{i=1}^{n}b_i  = s}.$
	
	If $a_0 = 0,$ then   $m_1 \in \tilde{I}^s$ and so   $\bar{m} \in \tilde{I}^s$.
	
	Now we assume that $a_0 \neq 0$ and $b_{r+1}+\cdots+b_n \geq  a_0.$ Here $m_1x_{r+1}^{kb_{r+1}}  \cdots x_n^{kb_n}\divides\lcm(m_1,m_2) =\bar{m}$.
	Then we can express   $ 	m_1x_{r+1}^{kb_{r+1}}  \cdots x_n^{kb_n}= (x_0^{\min\{k,w(x_{0})\}}x_1^k)^{a_1}\cdots (x_0^{\min\{k,w(x_{0})\}}x_r^k)^{a_r} [(x_0^{\max\{k,w(x_{0})\}})^{a_0}\\
	x_{r+1}^{kb_{r+1}}  \cdots x_n^{kb_n}]. $ Since $x_{i}^kx_0^{\max\{k,w(x_{0})\}} \in \mathcal{G}(\tilde{I})$ for $r+1 \leq i \leq n,$ $(x_0^{\max\{k,w(x_{0})\}})^{a_0}x_{r+1}^{kb_{r+1}}  \cdots x_n^{kb_n}$ can be expressed as a multiple of product of $a_0$ elements of $\mathcal{G}(\tilde{I})$. So $m_1x_{r+1}^{kb_{r+1}}  \cdots x_n^{kb_n} \in I^{(a_1+a_2+\cdots+a_r)+a_0} = \tilde{I}^s$. Hence $\bar{m} \in \tilde{I}^s$.

	Finally, we assume that $a_0 \neq 0$ and $b_{r+1}+\cdots+b_n <  a_0.$ Here $ (x_0^{\max\{k,w(x_{0})\}})^{a_0}(x_0^{\min\{k,w(x_{0})\}})^{a_1 +\cdots+a_r}\\ m_2 \divides\lcm(m_1,m_2) = \bar{m}$. Then we can express    
	\begin{align*}
		\hspace*{0.5cm}  	&\hspace*{0.43cm}(x_0^{\max\{k,w(x_{0})\}})^{a_0}(x_0^{\min\{k,w(x_{0})\}})^{a_1 +\cdots+a_r} m_2\\
		&=(x_0^{\max\{k,w(x_{0})\}})^{a_0}(x_0^{\min\{k,w(x_{0})\}})^{a_1 +\cdots+a_r} x_1^{kb_1} \cdots  x_r^{kb_r} x_{r+1}^{kb_{r+1}}  \cdots x_n^{kb_n}\\
		&= (x_0^{\max\{k,w(x_{0})\}})^{a_0 -(b_{r+1}+\cdots+b_n  )  }(x_0^{\min\{k,w(x_{0})\}})^{a_1 +\cdots+a_r} x_1^{kb_1} \cdots  x_r^{kb_r}\\
		 &	\hspace*{6cm}[x_{r+1}^{kb_{r+1}}  \cdots x_n^{kb_n}
		(x_0^{\max\{k,w(x_{0})\}})^{(b_{r+1}+\cdots+b_n  )  }] \\
		&= (x_0^{{\max\{k,w(x_{0})\}}-{\min\{k,w(x_{0})\}}})^{a_0 -(b_{r+1}+\cdots+b_n  )  }[(x_0^{\min\{k,w(x_{0})\}})^{a_0-(b_{r+1}+\cdots+b_n  ) +a_1 +\cdots+a_r} x_1^{kb_1} \cdots  x_r^{kb_r}]\\
		& \hspace*{6cm}[(x_{r+1}^kx_0^{\max\{k,w(x_{0})\}})^{b_{r+1}} \cdots (x_n^kx_0^{\max\{k,w(x_{0})\}})^{b_n}]\\
		&= (x_0^{{\max\{k,w(x_{0})\}}-{\min\{k,w(x_{0})\}}})^{a_0 -(b_{r+1}+\cdots+b_n  )      }[(x_0^{\min\{k,w(x_{0})\}})^{b_1 +\cdots+b_r} x_1^{kb_1} \cdots  x_r^{kb_r}]\\
		&\hspace*{6cm}  [(x_{r+1}^kx_0^{\max\{k,w(x_{0})\}})^{b_{r+1}} \cdots (x_n^kx_0^{\max\{k,w(x_{0})\}})^{b_n}]\\
		&= (x_0^{{\max\{k,w(x_{0})\}}-{\min\{k,w(x_{0})\}}})^{a_0 -(b_{r+1}+\cdots+b_n  )      } [(x_0^{\min\{k,w(x_{0})\}}x_1^k)^{b_1} \cdots  (x_0^{\min\{k,w(x_{0})\}} x_r^k)^{b_r}]\\
		& \hspace*{6cm}  [(x_{r+1}^kx_0^{\max\{k,w(x_{0})\}})^{b_{r+1}} \cdots (x_n^kx_0^{\max\{k,w(x_{0})\}})^{b_n}]. 
	\end{align*} 
	So     $ (x_0^{\max\{k,w(x_{0})\}})^{a_0}(x_0^{\min\{k,w(x_{0})\}} )^{a_1 +\cdots+a_r} m_2 \in \tilde{I}^{(b_1   +\cdots+b_r) + (b_{r+1} + \cdots+ b_n)} =   \tilde{I}^s$. Therefore $\bar{m} \in \tilde{I}^s$. Hence the proof follows.
\end{proof}

\end{document}